\documentclass{amsart}

\usepackage[english]{babel}

\usepackage[letterpaper,top=2cm,bottom=2cm,left=3cm,right=3cm,marginparwidth=1.75cm]{geometry}

\usepackage{amsmath,amsthm}
\usepackage{graphicx}
\usepackage{subcaption}
\usepackage{mathtools}
\usepackage[colorlinks=true, allcolors=blue]{hyperref}
\usepackage{mathrsfs}
\usepackage{amsfonts}
\usepackage{amssymb}
\usepackage{enumitem}
\usepackage{xcolor}
\usepackage{stmaryrd}

\theoremstyle{definition}
\newtheorem{definition}{Definition}[section]
\newtheorem{lemma}[definition]{Lemma}
\newtheorem{theorem}[definition]{Theorem}
\newtheorem{corollary}[definition]{Corollary}

\newtheorem{example}[definition]{Example}

\usepackage{indentfirst}

\newcommand{\Def}{\coloneqq}

\newcommand{\R}{\mathbb{R}}
\newcommand{\C}{\mathbb{C}}

\newcommand{\N}{\mathbb{N}}

\newcommand{\abs}[1]{\left| {#1} \right|}

\newcommand{\DD}{\mathcal{D}}

\title{On Polynomial Covariants, $k$-Polarity, and the Location of Zeros and Critical Points}
\date{}

\begin{document}
\allowdisplaybreaks

\author{Hristo Sendov}
\address{Department of Statistical and Actuarial Sciences \\
Department of Mathematics \\
Western University \\
1151 Richmond Str. \\
London, ON, N6A 5B7 Canada}
\email{hsendov@uwo.ca}

\author{Ao Shen}
\address{Department of Mathematics \\
Western University \\
1151 Richmond Str. \\
London, ON, N6A 5B7 Canada}
\email{ashen33@uwo.ca}

\thanks{The second author was partially supported by the Natural Sciences and Engineering Research Council (NSERC) of Canada. (Grant number RGPIN-2020-06425.)}

\begin{abstract}
For two polynomials $f_1,f_2$ of formal degrees $p$ and $q$ respectively, we consider the bilinear covariant
\begin{equation*} 
    g_m(f_1, f_2)(z) \Def \sum_{j=0}^m (-1)^j \binom{p-j}{m-j} \binom{q-m+j}{j} f_1^{(j)}(z)f_2^{(m-j)}(z),
\end{equation*}
for $0 \le m \leq \min \{p,q\}$. In this paper, we derive a new representation of $g_m$ in terms of polar derivatives and apolarity, and use it to obtain a compact formula for the coefficients of $g_m$. We then show that the vanishing conditions $g_m(f_1, f_2) \equiv 0, \ldots, g_{m-k+1}(f_1, f_2) \equiv 0$ imply that every circular domain containing the zeros of $f_1$ contains a zero of every $l$-th polar derivative of $f_2$, for $0 \leq l \leq k-1$.  When $p=q=m$, the vanishing conditions are equivalent to $k$-polarity defined by Goodman in 1962. Finally, using polar convexity, we strengthen a result on the location of the zeros of $g_m(f_1, f_2)(z)$ formulated by Obreshkov in 1963.
\end{abstract}



\maketitle

\section{Introduction}

Let $\C$ be the set of complex numbers and $\C^*:=\C\cup \{\infty\}$.
Let $\mathcal{P}_n$ be the set of polynomials with coefficients in $\C$ of degree $n$, and let $\overline{\mathcal{P}}_n$ be the space of polynomials with coefficients in $\C$ of degree less than or equal to $n$. The space of constant polynomials is $\overline{\mathcal{P}}_0$.  If a nonzero polynomial $f \in \overline{\mathcal{P}}_n$ has algebraic degree $m < n$, then we consider $\infty$ to be a zero of $f$ of multiplicity $n-m$. For example, $\infty$ is a zero of multiplicity $n$ of a non-zero constant polynomial in $\overline{ \mathcal{P}}_n$, while a non-zero constant polynomial in $ \mathcal{P}_0$ has no zeros.

Throughout this paper we consider two polynomials 
\begin{equation*}
    f_1(z) \Def \sum_{j=0}^p \binom{p}{j} a_j z^j \in \overline{\mathcal{P}}_p
\,\,\, \mbox{ and } \,\,\,
    f_2(z) \Def \sum_{j=0}^q \binom{q}{j} b_j z^j \in \overline{\mathcal{P}}_q.
\end{equation*} 
Let $0 \le m \leq \min \{p,q\}$. In \cite{[Obr63]} Obreshkov considered the following polynomial: 
\begin{equation} 
\label{eq: g_m}
    g_m(z) \Def \sum_{j=0}^m (-1)^j \binom{p-j}{m-j} \binom{q-m+j}{j} f_1^{(j)}(z)f_2^{(m-j)}(z).
\end{equation}
For $m=0,1,2$, we have 
\begin{align*}
    g_0(z) &= f_1(z)f_2(z), \\
    g_1(z) &= pf_1(z)f_2'(z) - qf_1'(z)f_2(z), \mbox{ and } \\
    g_2(z) &= \binom{p}{2} f_1(z) f_2''(z) - (p-1)(q-1)f_1'(z) f_2'(z) + \binom{q}{2} f_1''(z) f_2(z).
\end{align*}
The polynomial $g_m(z)$ depends on the polynomials $f_1(z),f_2(z)$, their degrees $p,q$, and the parameter $m$.  
To emphasize the polynomials $f_1(z),f_2(z)$, sometimes we use the notation $g_m(f_1, f_2)$. 
Note that if $m > \min \{p,q\}$, then $g_m(z) \equiv 0$. The polynomial $g_m(z)$ is almost symmetric with respect to $f_1$ and $f_2$, that is we have 
\begin{align}
    g_m(f_2, f_1)(z) &= \sum_{j=0}^m (-1)^j \binom{q-j}{m-j} \binom{p-m+j}{j} f_2^{(j)}(z) f_1^{(m-j)}(z)
    \nonumber \\
   &= \sum_{l=0}^m (-1)^{m-l} \binom{q-m+l}{l} \binom{p-l}{m-l} f_2^{(m-l)}(z) f_1^{(l)}(z) \nonumber \\
   &= (-1)^m g_m(f_1, f_2)(z),   \label{2026-07-08-switch}
\end{align}
where in the second equality we substituted $l \Def m-j$. This gives another representation of $g_m(z)$:
\begin{equation}
    \label{eq: alt g_m}
    g_m(f_1, f_2)(z) = (-1)^m \sum_{j=0}^m (-1)^j \binom{q-j}{m-j} \binom{p-m+j}{j} f_2^{(j)}(z) f_1^{(m-j)}(z).
\end{equation}

It is shown in \cite[p. 325]{[Obr63]} that the algebraic degree of $g_m(z)$ is at most $p+q-2m$, that is
$$
g_m(f_1,f_2) \in \overline{\mathcal{P}}_{p+q-2m}.
$$
The motivation for studying \eqref{eq: g_m} is that up to a constant, this is the general form for the covariants that are bilinear in $f_1(z)$ and $f_2(z)$ and their derivatives. To explain what covariants are consider a  nontrivial M\"{o}bius transformation
\begin{equation*}
    T(z) \Def \frac{\alpha z + \beta }{\gamma z + \delta}, \quad \Delta \Def \alpha \delta - \beta \gamma \neq 0.
\end{equation*} 
For any polynomial $f \in \overline{\mathcal{P}}_n$, we define the action 
\begin{align*}
    T_{n}[f](z) \Def (\gamma z + \delta)^n f(T(z)).
\end{align*} 
It is easy to see that if $z_1,\ldots, z_n$ are the zeros of $f$, then $T^{-1}(z_1),\ldots, T^{-1}(z_n)$ are the zeros of 
$T_{n}[f]$.

\begin{definition}
\label{2026-08-15-defn}
    A map $P : \overline{\mathcal{P}}_{d_1} \times \cdots \times \overline{\mathcal{P}}_{d_k} \to \overline{\mathcal{P}}_d$ is a  \textit{covariant} if there is a $w \in \N$, such that 
    \begin{align*}
         P( T_{d_1}[f_1](z), \ldots, T_{d_k}[f_k](z)) = \Delta^w T_d[P(f_1, \ldots, f_k)](z)
    \end{align*}
holds for any nontrivial M\"{o}bius transformation $T$, any $(f_1,\ldots, f_k) \in \overline{\mathcal{P}}_{d_1} \times \cdots \times \overline{\mathcal{P}}_{d_k}$ 
and any $z \in \C^*$. 
\end{definition}

In particular, if $P : \overline{\mathcal{P}}_{d_1} \times \cdots \times \overline{\mathcal{P}}_{d_k} \to  \overline{\mathcal{P}}_0$ is a covariant, we call $P$ an \textit{invariant}. More precisely, we have the following definition.

\begin{definition} 
    We call $I: \overline{\mathcal{P}}_{d_1} \times \cdots \times \overline{\mathcal{P}}_{d_k} \to  \C$ an \textit{invariant} if there is a $w \in \N$, such that  
    \begin{align*}
            I(f_1, \ldots, f_k) = \Delta^w I( T_{d_1}[f_1], \ldots, T_{d_k}[f_k])
        \end{align*}
    holds for any nontrivial M\"{o}bius transformation $T$ and  
    any $(f_1,\ldots, f_k) \in \overline{\mathcal{P}}_{d_1} \times \cdots \times \overline{\mathcal{P}}_{d_k}$.
\end{definition}

The following theorem was established in \cite[Theorem 5]{[Obr63]}.

\begin{theorem}[Obreshkov] 
\label{2026-07-02-obresh}
\label{thm: thm 5 in Obreshkov1}
Let $f_1(z) \in \overline{\mathcal{P}}_p$ and $f_2(z) \in \overline{\mathcal{P}}_q$ be arbitrary polynomials and let 
$0 \le m \leq \min \{p,q\}$. Then, the polynomial $\eqref{eq: g_m}$ is a covariant of the polynomials $f_1(z)$ and $f_2(z)$. Moreover, up to a constant factor, every covariant of the polynomials $f_1(z)$ and $f_2(z)$, which is bilinear
in $f_1(z)$ and $f_2(z)$ and their derivatives has the form \eqref{eq: g_m}.
\end{theorem}


In addition, the polynomial $g_m(z)$ captures both the higher-order polar derivatives of $f_2(z)$ and the notion of apolarity between $f_1(z)$ and $f_2(z)$, as we now explain. For any $u\in \C^*$ and $f \in \overline{\mathcal{P}}_n$, the polar derivative, $\DD_u f(z) \in \overline{\mathcal{P}}_{n-1}$, is defined to be
\begin{align*}
\DD_u f(z) :=  
\begin{cases}
n f(z) - (z-u) f'(z) &\text{ if } u\neq \infty, \\ 
f'(z) &\text{ if } u=\infty.
\end{cases} 
\end{align*}
Note that if $f \in \mathcal{P}_n$ is of algebraic degree $n$, then the algebraic degree of 
$\DD_u f (z)$ is at most $n-1$, but could be lower.  Setting $p = m = 1$, $q = n$, and 
\begin{equation*}
    f_1(z) = \begin{cases}
        u-z & u \in \C, \\
        1 & u = \infty,
    \end{cases}
\end{equation*} 
we have 
\begin{align*}
\DD_u f_2(z)  =  g_1(f_1,f_2)(z).
\end{align*} 

The higher-order polar derivatives of $f \in \overline{\mathcal{P}}_n$ are defined inductively by
\begin{align*}
\DD_{u_1, \ldots, u_m}f(z):= \DD_{u_m} \big(\DD_{u_1, \ldots, u_{m-1}} f(z)\big) \in \overline{\mathcal{P}}_{n-m}.
\end{align*}
When the poles are equal to each other $u_1 = \cdots = u_m =: u$, we use the short hand notation
$$
\DD^m_u f(z) \Def \DD_{u, \ldots, u} f(z).
$$

Let $u_1, \ldots, u_m \in \C^*$, for $1 \le m \le q$, and let  $f_1(z) = (u_{1}-z) \cdots (u_{m}-z) \in \overline{\mathcal{P}}_p$. We assume that if $u_i = \infty$, then the $i$-th term in the definition of $f_1(z)$ is $1$. 
An inductive argument shows that setting $p = m \le q$, we have
\begin{align}
\label{2026-07-02-ident}
 \DD_{u_1, \ldots, u_m}f_2(z) = \sum_{j=0}^m (-1)^j \binom{q-m+j}{j} f_1^{(j)}(z)f_2^{(m-j)}(z) =  g_m(z) .
\end{align}
Equivalently, setting $p=m$ in \eqref{eq: alt g_m}, we have
\begin{equation}
    \label{eq: D_u_1, ..., u_m as transvectant, alt}
    \DD_{u_1, \ldots, u_m} f_2(z) = (-1)^m \sum_{j=0}^m (-1)^j \binom{q-j}{m-j} f_2^{(j)}(z) f_1^{(m-j)}(z).
\end{equation}
  
In particular if $p=q=m$, then
$$
g_m(z) =  \sum_{j=0}^m (-1)^j f_1^{(j)}(z)f_2^{(m-j)}(z) = \sum_{j=0}^m (-1)^j f_1^{(j)}(0)f_2^{(m-j)}(0) \in \overline{\mathcal{P}}_{0},
$$
where the last equality follows by differentiating the first sum to see that it does not depend on $z$.
For $f_1, f_2 \in \overline{\mathcal{P}}_n$ define 
\begin{align}
\label{2026-07-02-const}
    \langle f_1, f_2 \rangle_n \Def \sum_{j=0}^n (-1)^j f_1^{(j)}(0)f_2^{(n-j)}(0) = n! \sum_{j=0}^n (-1)^j\binom{n}{j} a_j b_{n-j}.
\end{align} 
From the above, we have
$$
\langle f_1, f_2 \rangle_n  = (-1)^n\langle f_2, f_1 \rangle_n.
$$

\begin{definition}
The polynomials $f_1, f_2 \in \overline{\mathcal{P}}_n$ are {\it apolar} if $\langle f_1, f_2 \rangle_n = 0$. 
\end{definition}

To conform with later notation apolar polynomials are also called {\it $1$-polar}.
The notion of apolarity is studied in the work of Dieudonn\'e in \cite{[Die32]},  who established the following result.

\begin{theorem}[Dieudonn\'e]
    The map $I: \overline{\mathcal{P}}_n \times \overline{\mathcal{P}}_n \to \C$ is a bilinear invariant
    if and only if up to a constant factor $I = \langle \cdot, \cdot \rangle_n$.
\end{theorem}

Dieudonn\'e's theorem is a particular case of Theorem~\ref{thm: thm 5 in Obreshkov1}. Indeed, since $0 \le m \leq \min \{p,q\}$, we have that $p+q-2m = 0$ if and only if $p = q = m$. Hence, up to a constant, $\langle \cdot, \cdot \rangle_m$ is the unique bilinear invariant.

A notable property of apolar polynomials was discovered by Grace in 1902. Informally, it says that the zeros of $f_1$ and $f_2$ cannot be separated by a circular domain. A {\it circular domain} (open or closed) is the interior or exterior of a circle, or a half-plane determined by a line in the extended complex plane.

\begin{theorem}[Grace]
    If $f_1, f_2 \in \overline{\mathcal{P}}_n$ are apolar, then every circular domain that contains the zeros of $f_1$ contains at least one zero of $f_2$.
\end{theorem}

The next lemma shows that the apolarity form gives an interesting way to evaluate $f^{(m)}(u)$ for any $u \in \C$, reminiscent of Cauchy's integral formula.  We adopt the convention that the polynomials in the apolar forms are in the variable $u$.

\begin{lemma} 
\label{2026-07-08-lem}
For $f_2 \in \overline{\mathcal{P}}_q$ and $0 \leq m \leq q$, we have 
\begin{equation}
\label{eq: apolarity form with (z-u)^n-k}
  f_2^{(m)}(z) = \frac{(-1)^m}{ (q-m)! }  \langle f_2(u), (u-z)^{q-m} \rangle_q.
\end{equation}
\end{lemma}

\begin{proof}
    By \eqref{2026-07-02-const}, we have 
    \begin{align*}
        \langle f_2(u), (u-z)^{q-m} \rangle_q &= \sum_{j=m}^{q} (-1)^j f_2^{(j)}(0) \frac{(q-m)!}{(j-m)!} (-z)^{j-m}
        = (-1)^m (q-m)! \sum_{j=m}^q \frac{j!}{(j-m)!} b_j z^{j-m} \\
        &= (-1)^m (q-m)! f_2^{(m)}(z)
    \end{align*}
    as desired.
\end{proof}

In the last lemma, let $m=1$ and let $z$ be such that $f_2^{(1)}(z)=0$. Then the polynomial $(u-z)^{q-1} \in \overline{\mathcal{P}}_q$ has a zero at $\infty$ and Grace's theorem implies that every unbounded circular domain that contains a critical point of $f_2$, also contains a zero of $f_2$. This agrees with the Gauss-Lucas theorem.

In \cite{[Goo62]} Goodman extended the notion of apolarity to $k$-polarity in the following way. 

\begin{definition}
\label{2026-07-02-defn}
 The polynomials $f_1, f_2 \in \overline{\mathcal{P}}_n$ are \textit{$k$-polar}, $1 \le k \le n$, 
  if their coefficients satisfy the $k^2$ conditions
  $$
  \sum_{j=0}^{n-k+1}(-1)^j {n-k+1 \choose j} a_{s-j}b_{j+h} = 0
  $$
  for all $h=0,\ldots, k-1$, $s=n,\ldots, n-k+1$.
\end{definition}
 
Notice that $1$-polarity is the same as apolarity.  Goodman \cite[Theorem 1]{[Goo62]} then proved the following extension  of Grace's theorem.
\begin{theorem}
    \label{Goodman-Grace}
    If  $f_1, f_2 \in \overline{\mathcal{P}}_n$ are $k$-polar, then every circular domain that contains the zeros of $f_1$ contains at least $k$ zeros of $f_2$.
\end{theorem}

As mentioned, the algebraic degree of $g_m(z)$ is at most $p+q-2m$.
We have the following remarkable geometric property for the location of the zeros of the covariant $g_m(z)$, established in Theorem 6 in \cite{[Obr63]}.

\begin{theorem}\label{thm: thm 6 in Obreshkov1}
    Let $f_1(z) \in \overline{\mathcal{P}}_p$ and $f_2(z) \in \overline{\mathcal{P}}_q$ and let 
$0 \le m \leq \min \{p,q\}$. If there are two disjoint circular domains $K_1$ and $K_2$, such that the zeros of $f_1$ are in $K_1$ and the zeros of $f_2$ are in $K_2$, then $g_m$  has $p-m$ zeros in $K_1$ and $q-m$ zeros in $K_2$.
\end{theorem}

Obreshkov established the above theorem for polynomials $f_1(z) \in {\mathcal{P}}_p$, $f_2(z) \in {\mathcal{P}}_q$ and $g_m(f_1, f_2) \in \mathcal{P}_{p+q-2m}$. When $f_1(z) \in {\mathcal{P}}_p$ and $f_2(z) \in {\mathcal{P}}_q$, it is still possible that the algebraic degree of $g_m(f_1, f_2)$ is less than $p+q-2m$. An example is provided in Section~\ref{2026-10-08-sect}. In this case, the proof of Theorem 6 in \cite{[Obr63]} only establishes that the finite zeros of $g_m(f_1, f_2)$ are in $K_1 \cup K_2$, and in particular $g_m(f_1, f_2) \not \equiv 0$. We show that the theorem still applies in the stated wider generality if we include $\infty$ as a zero for $f_1$, $f_2$ and $g_m(f_1, f_2)$ with the corresponding multiplicity.

\begin{proof}[Proof of Theorem~\ref{thm: thm 6 in Obreshkov1}.]
Let $T$ be a M\"obius transformation, such that the polynomials $T_p[f_1]$, $T_q[f_2]$ and $T_{p+q-2m}[g_m(f_1, f_2)]$ have full degrees. This is possible since the assumptions imply that $f_1$ and $f_2$ are nonzero, and the above discussion then shows that $g_m(f_1, f_2)$ is nonzero. By Theorem~\ref{2026-07-02-obresh}, we have 
\begin{equation*}
    g_m(T_p[f_1], T_q[f_2]) = \Delta^{m} T_{p+q-2m}[g_m(f_1, f_2)].
\end{equation*} 
(To see that the power of $\Delta$ is indeed $m$, take $T(z) = \lambda z$ in Definition~\ref{2026-08-15-defn}.)
We also have that the zeros of $T_p[f_1]$ are in $T^{-1}(K_1)$ and the zeros of $T_q[f_2]$ are in $T^{-1}(K_2)$. Hence we can apply Theorem 6 in \cite{[Obr63]} to these polynomials and the circular domains, and we get that $T^{-1}(K_1)$ contains $p-m$ zeros of $T_{p+q-2m}[g_m(f_1, f_2)]$ and $T^{-1}(K_2)$ contains $q-m$ zeros of $T_{p+q-2m}[g_m(f_1, f_2)]$. Pulling back by $T^{-1}$ gives the desired result. 
\end{proof}

A special case of Theorem~\ref{thm: thm 6 in Obreshkov1}, using \eqref{2026-07-02-ident}, is the following theorem of Laguerre  for polar derivatives. 

\begin{theorem}[Laguerre]
\label{2026-07-21-lag}
    Let $f \in \overline{\mathcal{P}}_n$ and $u \in \C^*$. Then every circular domain that contains the zeros of $f$ but not $u$ contains the zeros of $\DD_u f$.
\end{theorem}

The polynomial $g_m(z)$ is also studied in classical invariant theory and it is also known as the {\it $m$-th transvectant}. 
For $f_1 \in \overline{\mathcal{P}}_p$ and $f_2\in\overline{\mathcal{P}}_q$, let
\begin{equation}
\label{2026-10-09-F12}
    F_1(X,Y) \Def Y^pf_1(X/Y) \,\,\, \mbox{ and } \,\,\, F_2(X,Y) \Def Y^qf_2(X/Y)
\end{equation} 
be the homogenization of $f_i$ and define the {\it omega-process} operator 
\begin{equation}
\label{2026-10-09-Omega}
    \Omega \Def \frac{\partial^2}{\partial X_1 \partial Y_2} - \frac{\partial^2}{\partial X_2 \partial Y_1}.
\end{equation} 
Then the $m$-th transvectant is defined as
\begin{equation*} 
    (f_1, f_2)^{(m)}(X,Y) \Def \left. \Omega^m (F_1(X_1,Y_1)F_2(X_2,Y_2)) \right|_{X = X_1 = X_2, Y = Y_1 = Y_2}
\end{equation*} 

To obtain an explicit expression for $(f_1, f_2)^{(m)}$ note that 
\begin{align}
    \Omega^m &= \sum_{j=0}^m (-1)^j \binom{m}{j} \left( \frac{\partial^2}{\partial X_1 \partial Y_2} \right)^{m-j} \left( \frac{\partial^2}{\partial X_2 \partial Y_1} \right)^j \nonumber \\
    &= \sum_{j=0}^m (-1)^j \binom{m}{j} \frac{\partial^{m-j}}{\partial X_1^{m-j}} \frac{\partial^j}{\partial Y_1^j} \frac{\partial^{m-j}}{\partial Y_2^{m-j}} \frac{\partial^j}{\partial X_2^j}, \label{2026-10-09-Omega^m}
\end{align}
hence we have
\begin{equation*}
    (f_1, f_2)^{(m)}(X,Y) = \sum_{j=0}^m (-1)^j \binom{m}{j} \frac{\partial^m F_1(X, Y)}{\partial^{m-j} X \partial^j Y} \frac{\partial^m F_2(X, Y)}{\partial^{j} X \partial^{m-j} Y}.
\end{equation*}
It can be shown, see \cite[Theorem 5.6]{[Olv99]}, that
\begin{equation*} 
    g_m(f_1,f_2)(z) = (-1)^m \frac{1}{m!} (f_1,f_2)^{(m)}(z,1).
\end{equation*}

{\bf Main results and overview of the paper.}
In Section~\ref{2026-07-02-sect}, we give a new representation formula of the covariant $g_m$ in terms of the polar derivative and the apolar form, see Theorem~\ref{thm: identity on g_m, D_u and apolarity}.  It allows us to obtain a compact formula for the coefficients of $g_m$. In particular, we give a condition, in terms of apolarity, on when $\deg g_m < p+q-2m$. This condition extends Corollary~4.3 in  \cite{[SS19]} and allows us to obtain a short proof of a part of Theorem~\ref{thm: thm 6 in Obreshkov1}.

In Section~\ref{2026-07-02-sectlast}, we study polynomials $f_1 \in \overline{\mathcal{P}}_p$ and $f_2 \in\overline{\mathcal{P}}_q$ that make $k$ consecutive covariants vanish, that is, $g_m(f_1, f_2) \equiv 0, \ldots, g_{m-k+1}(f_1, f_2) \equiv 0$ for some $1 \leq k \leq m \leq \min(p,q)$. For such $f_1$ and $f_2$, we show in Theorem~\ref{2026-09-03-thm} that if $K$ is a circular domain that contains the zeros of $f_1$, then it contains a zero of every $l$-th polar derivative of $f_2$, for $0 \leq l \leq k-1$. We show that when $p = q = m$, $k$-polarity is equivalent to the vanishing conditions  $g_m(f_1, f_2) \equiv 0, \ldots, g_{m-k+1}(f_1, f_2) \equiv 0$. This is proved in Theorem~\ref{thm: equivalence of k-polarity}.

Theorem~\ref{2026-07-24-mainthm} in Section~\ref{2026-08-14-sec} gives a strengthening of Theorem~\ref{thm: thm 6 in Obreshkov1} using polar convexity. The background on polar convexity and the preliminary facts needed for the proof of Theorem~\ref{2026-07-24-mainthm} are also given in Section~\ref{2026-08-14-sec}.  



\section{A concise representation of $g_m(z)$ and its coefficients}
\label{2026-07-02-sect}

In this section, we give a new representation of the polynomial $g_m(z)$ in terms of the invariant form \eqref{2026-07-02-const} and polar derivatives. This gives a concise formula for the coefficients of $g_m(z)$ and in particular allows to characterize when the algebraic degree of $g_m(z)$ is strictly less than $p+q-2m$. In particular, this extends Corollary~4.3 in \cite{[SS19]}. 



\subsection{A representation formula}

It is difficult to infer properties of $g_m(z)$ directly from its definition \eqref{eq: g_m}. 
Next theorem gives a concise representation of the covariant $g_m(z)$. Our proof is direct and elementary. 
A more general formula can be found in Theorem 7.2 in \cite{[AC19]} or Theorem 6.1 in \cite{[AC12]} for a special case.

\begin{theorem} 
\label{thm: identity on g_m, D_u and apolarity}
Let $f_1\in \overline{\mathcal P}_p$, $f_2\in \overline{\mathcal P}_q$ and let
$0\le m\le \min\{p,q\}$. Then we have
\begin{align} 
\label{eq: g_m, D_u and apolarity}
    g_m(f_1,f_2)(z)
    &=    \frac{(-1)^{q-m}}{(p-m)!(q-m)!}  \left\langle (u-z)^{q-m}\DD_z^{p-m}f_1(u), f_2(u) \right\rangle_q \\
   &=\frac{1}{(p-m)!(q-m)!}\left\langle f_1(u), (u-z)^{p-m}\DD_z^{q-m}f_2(u) \right\rangle_p . \nonumber
\end{align}
\end{theorem}

\begin{proof}   
To simplify the notation we let 
    \begin{equation*}
        P_z(u) \Def (u-z)^{q-m}\DD_z^{p-m}f_1(u).
    \end{equation*}
By Lemma~\ref{2026-07-13-lemma1}, for every $z \in \C$, we have \begin{equation}
        \label{P_u in covariant in proof}
        P_z(u) = \frac{1}{m!} \sum_{j=0}^{p-m} (-1)^j\binom{p-m}{j} (p-j)! (u-z)^{q-m+j} f_1^{(j)}(u),
    \end{equation}
and when $0 \leq l \leq m$, by Lemma~\ref{2026-07-09-lemma1} we have
    \begin{equation} 
    \label{eq: P_u^{(n-k+l)} and f^{(l)} at u in proof} 
    P_z^{(q-m+l)}(z) = (p-m)!(q-m)! \binom{p-l}{m-l} \binom{q-m+l}{l} f_1^{(l)}(z). 
    \end{equation} 
Formula \eqref{P_u in covariant in proof} shows that 
\begin{align*}
P_z^{(l)}(z) = 0, \mbox{ for $0 \leq l < q-m$}, 
\end{align*}
while the derivatives $P_z^{(l)}(z)$, for $q-m \leq l \leq q$, are given by \eqref{eq: P_u^{(n-k+l)} and f^{(l)} at u in proof}. 
Substituting everything into the right-hand side of \eqref{eq: g_m, D_u and apolarity}, we calculate
    \begin{align*}
        \langle P_z(u), f_2(u) \rangle_q &= \sum_{l=q-m}^q (-1)^l P_z^{(l)}(0) f_2^{(q-l)}(0) = \sum_{l=q-m}^q (-1)^l P_z^{(l)}(z) f_2^{(q-l)}(z)
    \\
    &= \sum_{l=0}^m (-1)^{l+q-m} P_z^{(l+q-m)}(z) f_2^{(m-l)}(z) \\
    &= (-1)^{q-m} (p-m)!(q-m)! \sum_{l=0}^m (-1)^l \binom{p-l}{m-l} \binom{q-m+l}{l} f_1^{(l)}(z)f_2^{(m-l)}(z) \\ 
    &= (-1)^{q-m} (p-m)!(q-m)! g_m(f_1, f_2)(z). 
    \end{align*} 
This establishes \eqref{eq: g_m, D_u and apolarity}.  The second formula follows by exchanging $f_1(u)$ and $f_2(u)$ and using \eqref{2026-07-08-switch}.
\end{proof}

\begin{corollary}
\label{2026-07-08-cor}
Let  $f_2\in \overline{\mathcal P}_q$ and let $\alpha _1, \ldots, \alpha _m \in \C^*$ for $1 \leq m \leq q$.
Let  $f_1(u) = (\alpha _{1}-u) \cdots (\alpha _{m}-u) \in \overline{\mathcal{P}}_m$ with the agreement that if $\alpha _j = \infty$, then the $j$-th term in the definition of $f_1(u)$ is $1$.  Then
    \begin{equation}
    \label{eq: rep formula for polar derivatives}
        \DD_{\alpha _1, \ldots, \alpha _m} f_2(z) = \frac{(-1)^{q-m}}{(q-m)!} \langle (u-z)^{q-m} f_1(u), f_2(u) \rangle_q = \frac{1}{(q-m)!} \langle f_1(u), \DD_z^{q-m}f_2(u) \rangle_m.
    \end{equation}
\end{corollary}

\begin{proof}
Use \eqref{2026-07-02-ident} with $p = m \le q$.
\end{proof}

When $\alpha_1= \cdots  = \alpha_m = \infty$, we have $f_1(u) \equiv 1$ and one sees that
Corollary~\ref{2026-07-08-cor} reduces to Lemma~\ref{2026-07-08-lem}. In the same case, the second formula says that $((q-m)!/m!)f_2^{(m)}(z)$ is the leading coefficient of $\DD_z^{q-m}f_2(u)$,
which is a particular case of \eqref{2026-07-08-ident} below.

One can apply \eqref{eq: rep formula for polar derivatives} back in \eqref{eq: g_m, D_u and apolarity} to get another representation of $g_m$.
\begin{corollary}
    \label{cor: alt identity on g_m, D_u and apolarity}
Let $f_1\in \overline{\mathcal P}_p$, $f_2\in \overline{\mathcal P}_q$ and let
$0\le m\le \min\{p,q\}$. Then we have
\begin{equation*} 
    g_m(f_1,f_2)(z)
    =    \frac{1}{(p-m)!(q-m)!}  \left\langle \DD_z^{p-m}f_1(u), \DD_z^{q-m} f_2(u) \right\rangle_m.
\end{equation*}
\end{corollary}

\begin{proof}
    Since $\DD_z^{p-m}f_1(u) \in \overline{\mathcal{P}}_m$, the second equality in \eqref{eq: rep formula for polar derivatives} gives 
    \begin{equation*}
        \langle (u-z)^{q-m} \DD_z^{p-m}f_1(u), f_2(u) \rangle_q = (-1)^{q-m} \langle \DD_z^{p-m}f_1(u), \DD_z^{q-m}f_2(u) \rangle_m.
    \end{equation*}
    Substituting this back in \eqref{eq: g_m, D_u and apolarity} gives the result.
\end{proof}

The next corollary gives a formula that is equivalent to \eqref{eq: g_m, D_u and apolarity}.
\begin{corollary}
    For $0 \leq m \leq \min \{p,q\}$ and $f_0 \in \overline{\mathcal{P}}_{p+q-2m}$, $f_1 \in \overline{\mathcal{P}}_p$, and $f_2 \in \overline{\mathcal{P}}_q$, we have 
    \begin{equation}
    \label{eq: Special case of an adjoint formula}
 \langle  f_0, g_m(f_1, f_2) \rangle_{p+q-2m} = \langle g_{p-m}(f_0, f_1), f_2 \rangle_q.
    \end{equation}
In fact, this identity is equivalent to \eqref{eq: g_m, D_u and apolarity}.
\end{corollary}

\begin{proof}
We first show that the identity holds for $f_0(u) = (u-\alpha)^{p+q-2m}$ for an $\alpha \in \C$. 
By Lemma~\ref{2026-07-13-lemma1}, we have
\begin{equation}
        \label{P_u with g_p-m in proof}
             (u-\alpha)^{q-m} \DD_{\alpha}^{p-m}f_1(u) = (-1)^{p-m} \frac{(p-m)!(q-m)!}{(p+q-2m)!} g_{p-m}((u-\alpha)^{p+q-2m}, f_1(u)).
\end{equation}
Apply \eqref{eq: apolarity form with (z-u)^n-k} with $m=0$ and $q$ replaced by $p+q-2m$ to obtain
\begin{align*}
\langle (u-\alpha)^{p+q-2m}, g_m(f_1, f_2)(u) \rangle_{p+q-2m} &= (-1)^{p+q-2m} \langle g_m(f_1, f_2)(u), (u-\alpha)^{p+q-2m} \rangle_{p+q-2m} \\
&= (-1)^{p+q-2m} (p+q-2m)! g_m(f_1, f_2)(\alpha) \\
 &= \frac{(-1)^{p-m}(p+q-2m)!}{(p-m)!(q-m)!}  \left\langle (u-\alpha)^{q-m} \DD_{\alpha}^{p-m}f_1(u), f_2(u) \right\rangle_q \\
&=  \left\langle g_{p-m}((u-\alpha)^{p+q-2m}, f_1(u)), f_2(u) \right\rangle_q,
\end{align*} 
where for the last two equalities we used \eqref{eq: g_m, D_u and apolarity} and \eqref{P_u with g_p-m in proof}, respectively.

   In the general case, let $\alpha_0, \ldots, \alpha_{p+q-2m} \in \C$ be distinct. Then $(u-\alpha_j)^{p+q-2m}$, $0 \leq j \leq p+q-2m$ is a basis for $\overline{\mathcal{P}}_{p+q-2m}$. By linearity,  the identity holds for any $f_0$ that is a linear combination of the basis polynomials.
   
   To see that the identity in the corollary implies \eqref{eq: g_m, D_u and apolarity}, just reverse the steps above.
\end{proof}

\subsection{The coefficients of $g_m$}
\label{2026-10-08-sect}

Let $\operatorname{coeff}_{z^k} f$ denote the coefficient in front of $z^k$ in $f(z)$. 
We now calculate the coefficients of $g_m$ using \eqref{eq: Special case of an adjoint formula}.
Taking $f_0(z) = z^{p+q-2m-k} \in \overline{\mathcal{P}}_{p+q-2m}$ in the left-hand side of \eqref{eq: Special case of an adjoint formula} and using \eqref{2026-07-02-const}, one obtains:
\begin{align*}
\langle f_0, g_m(f_1, f_2) \rangle_{p+q-2m} = (p+q-2m-k)! k! (-1)^{p+q-2m-k}   
\operatorname{coeff}_{z^{k}} g_m(f_1, f_2)(z).
\end{align*}
Then the right-hand side of \eqref{eq: Special case of an adjoint formula}, gives the formula
$$
\operatorname{coeff}_{z^{k}} g_m(f_1, f_2)(z)  = \frac{(-1)^{p+q-2m-k}}{(p+q-2m-k)! k!} \langle g_{p-m}(z^{p+q-2m-k}, f_1), f_2 \rangle_q.
$$
In particular, when $f_0(z) \equiv 1 \in \overline{\mathcal{P}}_{p+q-2m}$ in \eqref{eq: Special case of an adjoint formula}, one obtains:
\begin{align}
\label{2026-08-15-leading}
\operatorname{coeff}_{z^{p+q-2m}} g_m(f_1, f_2)(z) &= \frac{1}{(p-m)! (q-m)!} 
 \langle    f_1^{(p-m)} , f_2\rangle_q \\
 &= \frac{1}{(p-m)!(q-m)!}\langle f_1^{(p-m)}, f_2^{(q-m)} \rangle_m, \nonumber
\end{align}
where in the first equality we have $f_1^{(p-m)} \in  \overline{\mathcal{P}}_q$ and the last equality follows from Lemma~\ref{2026-07-09-lemma}.

A particular case of representation \eqref{2026-08-15-leading}, 
using \eqref{2026-07-02-ident} with $p=m \le q$, is
\begin{align}
\label{2026-07-08-ident}
\operatorname{coeff}_{z^{q-m}} \DD_{u_1, \ldots, u_m}f_2(z) = \operatorname{coeff}_{z^{q-m}}  g_m(z) 
=  \frac{1}{(q-m)!} \langle f_1, f_2 \rangle_q
=  \frac{1}{(q-m)!} \langle f_1, f_2^{(q-m)} \rangle_m.
\end{align}
Thus the degree of the polar derivative $\DD_{u_1, \ldots, u_m}f_2(z)$ is less than $q-m$ when 
$f_1, f_2 \in \overline{\mathcal{P}}_{q}$ are apolar, or equivalently, when
$f_1, f_2^{(q-m)} \in \overline{\mathcal{P}}_{m}$ are apolar. The latter is exactly Corollary 4.3 in \cite{[SS19]}.

Another particular case is the already observed fact that 
\begin{align*}
      \mbox{ If $p=q=m$, then }  g_m(f_1, f_2) = \langle f_1, f_2 \rangle_m.
\end{align*}

The next corollary gives a geometric criterion on when $g_m$ has full degree.
\begin{corollary} \label{lem: full deg condition2}
   Let $f_1\in \overline{\mathcal P}_p$, $f_2\in \overline{\mathcal P}_q$ and $0\le m\le \min\{p,q\}$, such that $f_1^{(p-m)}, f_2^{(q-m)} \not \equiv 0$. If there is a convex circular domain $K_i$, such that the zeros of $f_i$ are in $K_i$, $i=1,2$, and $K_1 \cap K_2 = \varnothing$, then the algebraic degree of  $g_m(f_1, f_2)$ is  $p+q-2m$. 
\end{corollary}

\begin{proof}
    The zeros of $f_1^{(p-m)}$ are in $K_1$ since they are in the convex hull of the zeros of $f_1$. Similarly, the zeros of $f_2^{(q-m)}$ are in $K_2$.
    Therefore $f_1^{(p-m)}$ and $f_2^{(q-m)}$ cannot be apolar. 
\end{proof}

The convexity condition in the corollary is necessary.
 For example, let $f_1(z) \Def z^2 - 1$ and $f_2(z) \Def z^2 - 4$. Then the zeros of $f_1$ and $f_2$ can be separated by the closed unit ball and its complement. However, 
$g_1(f_1, f_2)(z) = 12z$
has degree less than $p+q-2m = 2$. 




Part of the proof of Theorem~\ref{thm: thm 6 in Obreshkov1}, given in \cite[Theorem 6]{[Obr63]}, used Walsh coincidence theorem to show that the zeros of $g_m$ lie in $K_1 \cup K_2$. We can do this now directly.

\begin{corollary}
    Let $f_1\in \overline{\mathcal P}_p$, $f_2\in \overline{\mathcal P}_q$ and let
$0\le m\le \min\{p,q\}$. If $K_1$, $K_2$ are disjoint circular domains, such that the zeros of $f_1$ are in $K_1$ and the zeros of $f_2$ are in $K_2$, then the zeros of $g_m(f_1, f_2)$ are in $K_1 \cup K_2$.
\end{corollary}

\begin{proof}
    Let $\alpha$ be a zero of $g_m(f_1, f_2)$. If $\alpha$ is a zero of $f_1$ or $f_2$, then clearly $\alpha \in K_1 \cup K_2$. So assume $\alpha$ is not a zero of $f_1$ and $f_2$, and let $T$ be a M\"obius transform that maps $\infty$ to $\alpha$. Then $\infty$ is not a zero of $T_p[f_1]$ and $T_q[f_2]$, and hence they have algebraic degrees $p$ and $q$, respectively. By covariance of $g_m$, $\infty$ is a zero of $g_m(T_p[f_1], T_q[f_2]) = \Delta^{m} T_{p+q-2m}[g_m(f_1, f_2)]$, where $\Delta \neq 0$ is the determinant of $T$. So $g_m(T_p[f_1], T_q[f_2])$ has algebraic degree less than $p+q-2m$. Suppose $\infty \notin T^{-1}(K_1) \cup T^{-1}(K_2)$. Then $T^{-1}(K_1)$ and $T^{-1}(K_2)$ are convex circular domains. By Corollary~\ref{lem: full deg condition2}, $g_m(T_p[f_1], T_q[f_2])$ has full degree. This is a contradiction, and hence $\infty \in T^{-1}(K_1) \cup T^{-1}(K_2)$ and $\alpha \in K_1 \cup K_2$.
\end{proof}

%
%

\section{$k$-polarity}
\label{2026-07-02-sectlast}

The goal of this section is to show that $k$-polarity of $f_1, f_2 \in \overline{\mathcal{P}}_n$ is equivalent to the vanishing of the first $k$ consecutive covariant polynomials $g_n(f_1, f_2),\ldots, g_{n-k+1}(f_1, f_2)$. This is accomplished in Theorem~\ref{thm: equivalence of k-polarity}. We also show in Theorem~\ref{2026-09-03-thm} that for every circular domain $K$ that contains the zeros of $f_1$, if $f_2$ satisfies the vanishing condition, then $K$ contains a zero of every $l$-th polar derivative of $f_2$, for $0 \leq l \leq k-1$. A hint that the vanishing of a covariant is related to apolarity is the observation that if $g_m(f_1, f_2) \equiv 0$, then by Theorem~\ref{thm: thm 6 in Obreshkov1}, the zeros of $f_1$ and  $f_2$ cannot be separated by a circular domain.   But if $g_m(f_1, f_2) \equiv 0$ for only one $m \leq \min \{p,q\}$, then this does not imply that every circular domain that contains the zeros of $f_1$ contains more than one zero of $f_2$, as shown by the next example.

\begin{figure}[h]
    \centering
    \includegraphics[width=0.55\textwidth]{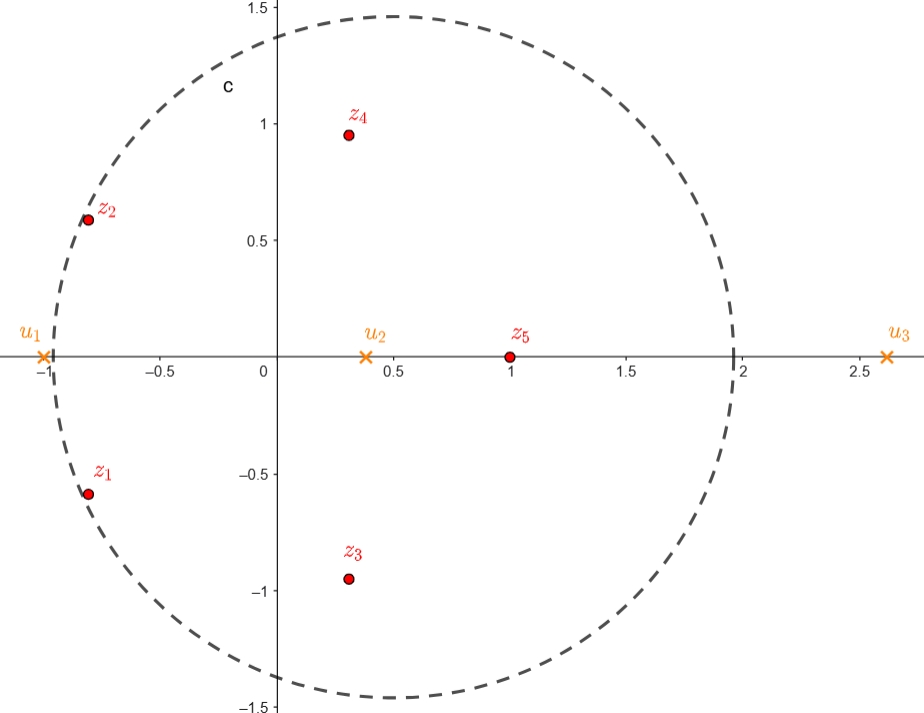}
    \caption{$z_1, \ldots, z_5$ are the zeros of $f_1$ and $u_1, u_2, u_3$ are the zeros of $f_2$, given in Example~\ref{ex: g_m=0 Counterexample}.}
    \label{fig: g_m=0 Counterexample}
\end{figure}

\begin{example} \label{ex: g_m=0 Counterexample}
    Let $p=q =5$. Let $f_1(z) \Def z^5-1$ and $f_2(z) = z^5 - 5z^3 -5z^2 + 1 = (z+1)^3(z^2-3z+1)$. Then $g_5(f_1, f_2) \equiv -240 \neq 0$, $g_4(f_1, f_2) \equiv 0$, and the circular domain 
$\{ z : \abs{z - 1/2 }\leq \sqrt{17/8} \}$ contains all zeros of $f_1$, but only the simple zero $(3-\sqrt{5})/2$ of $f_2$. See Figure~\ref{fig: g_m=0 Counterexample}.
\end{example}

\begin{lemma}
    \label{lem: one-step equivalence polar}
    Let $f_1\in\overline{\mathcal P}_p$,
    $f_2\in\overline{\mathcal P}_q$ and
    $1\leq m\leq\min\{p,q\}$.
    Then the following statements are equivalent.
    \begin{enumerate}[label=(\roman*), ref=\roman*]
        \item  \label{2026-10-09-lem32-i} $g_m(f_1,f_2)=g_{m-1}(f_1,f_2)\equiv0$.
        \item \label{2026-10-09-lem32-ii} For every $\alpha\in\C^*$,
        $g_{m-1}(\DD_\alpha f_1,f_2)\equiv0$.
        \item \label{2026-10-09-lem32-iii} For every  $\beta \in \C^*$, $g_{m-1}(f_1, \DD_{\beta} f_2) \equiv 0$.
        \item \label{2026-10-09-lem32-iv} For every $h\in\overline{\mathcal P}_1$,
        $g_m(f_1,hf_2)\equiv0$, where $hf_2 \in \overline{\mathcal P}_{q+1}$.
    \end{enumerate}
    In addition, if $m=\min\{p,q\}$, then the above conditions
    are equivalent to
    \begin{enumerate}[label=(\roman*), ref=\roman*, start = 5]
        \item \label{2026-10-09-lem32-v} For every $\alpha,\beta\in\C^*$,
        $g_{m-1}(\DD_\alpha f_1,\DD_\beta f_2)\equiv0$.
    \end{enumerate}
\end{lemma}

\begin{proof}
Suppose that \eqref{2026-10-09-lem32-i} holds. 
By  \eqref{eq:  downward one-step identity 1}, we have for every $\alpha \in \C$, 
\begin{align}
\label{2026-10-09-eq1}
        g_{m-1}(\DD_\alpha f_1,f_2)(z)
& = \frac{1}{p+q-2m+2} (
(p-m+1) \DD_\alpha g_{m-1}(f_1,f_2)(z)
+ m(z-\alpha)g_{m}(f_1,f_2)(z)) \\
&\equiv 0. \nonumber
\end{align}
 When $\alpha = \infty$, we have\
    \begin{align}
    \label{2026-07-23-infty}
        g_{m-1}(\DD_\infty f_1, f_2) = g_{m-1} \Big( \lim_{\alpha \to \infty} \frac{1}{\alpha} \DD_\alpha f_1, f_2 \Big) = \lim_{\alpha \to \infty} \frac{1}{\alpha}  g_{m-1} \big( \DD_\alpha f_1, f_2 \big) \equiv 0.
    \end{align}
Thus \eqref{2026-10-09-lem32-i} implies \eqref{2026-10-09-lem32-ii}.

Under the same assumption, for $h(z) = z-\beta \in \mathcal{P}_1$, equation \eqref{eq: one-step multiplication equivalence} gives
\begin{align}
\label{2026-10-09-eq2}
    g_m(f_1,hf_2)(z) 
    &=\frac{p+q-m+2}{p+q-2m+2}h(z)g_m(f_1,f_2)(z) 
    + \frac{p-m+1}{p+q-2m+2}\DD_\beta g_{m-1}(f_1,f_2)(z) \\
    &\equiv 0. \nonumber
\end{align}
If $h(z) = \beta \in \C$ is a constant, then $g_m(f_1,hf_2)(z) \equiv 0$  by 
\eqref{eq: one-step multiplication equivalence-1}
Thus, we see that
\eqref{2026-10-09-lem32-i} implies \eqref{2026-10-09-lem32-iv}.

If \eqref{2026-10-09-lem32-ii} holds, then for any $\alpha \in \C$, evaluating \eqref{2026-10-09-eq1} 
with $z = \alpha$, using the definition of a polar derivative, gives
\begin{align*}
    0 &= \frac{p-m+1}{p+q-2m+2} \DD_\alpha g_{m-1}(f_1, f_2)(\alpha) \\
    &= \frac{p-m+1}{p+q-2m+2}( (p+q-2m+2) g_{m-1}(f_1, f_2)(\alpha) + (\alpha - \alpha)g'_{m-1}(f_1, f_2)(\alpha)) \\
    &= (p-m+1) g_{m-1}(f_1, f_2)(\alpha).
\end{align*}
Since $\alpha \in \C$ is arbitrary, it follows that $ g_{m-1}(f_1, f_2) \equiv 0$. Plug this back to \eqref{2026-10-09-eq1} then gives
\begin{equation*}
    0 \equiv m(z-\alpha)g_m(f_1, f_2)(z).
\end{equation*}
Hence $g_m(f_1, f_2) \equiv 0$ and it follows that \eqref{2026-10-09-lem32-ii} implies \eqref{2026-10-09-lem32-i}.

Parts \eqref{2026-10-09-lem32-ii} and \eqref{2026-10-09-lem32-iii} are equivalent due to \eqref{2026-07-08-switch}.

Assume \eqref{2026-10-09-lem32-iv} holds. Evaluating \eqref{2026-10-09-eq2} with $z = \beta$, we have
\begin{equation*}
    0 = \frac{p-m+1}{p+q-2m+2} \DD_\beta g_{m-1}(f_1, f_2) (\beta) = \frac{p-m+1}{p+q-2m+2}((p+q-2m+2)g_{m-1}(f_1, f_2)(\beta)).
\end{equation*}
Since $\beta \in \C$ is arbitrary, we get $g_{m-1}(f_1, f_2) \equiv 0$. Substitute this back to \eqref{2026-10-09-eq2} gives
\begin{equation*}
    0 \equiv \frac{p+q-m+2}{p+q-2m+2}h(z)g_m(f_1,f_2)(z).
\end{equation*}
Thus $g_m(f_1,f_2) \equiv 0$. Therefore \eqref{2026-10-09-lem32-iv} 
implies \eqref{2026-10-09-lem32-i}.

Suppose now that $m = \min \{p,q\}$ and \eqref{2026-10-09-lem32-i} holds. Since  \eqref{2026-10-09-lem32-i} implies  \eqref{2026-10-09-lem32-ii}, we know that 
   $g_{m-1}(\DD_\alpha  f_1, f_2) \equiv 0$ for all $\alpha  \in \C^*$.   
   If $m = p \leq q$, then $m > \deg \DD_\alpha f_1$, and we have $g_{m}(\DD_\alpha  f_1, f_2) \equiv 0$. If $m = q < p$, then \eqref{eq:  downward one-step identity 1} also gives $g_{m}(\DD_\alpha  f_1, f_2) \equiv 0$.  
Apply \eqref{eq:  downward one-step identity 2}, with $m$ replaced by  $m-1$ and $f_1$ replaced by 
    $\DD_\alpha  f_1$, to obtain $g_{m-1}(\DD_\alpha  f_1, \DD_\beta  f_2) \equiv 0$
    for all $\alpha , \beta  \in \C$, since both terms in \eqref{eq:  downward one-step identity 2} vanish.
    When $\alpha$ or $\beta$ or both are $\infty$, one shows that the covariant vanishes with an argument analogous to \eqref{2026-07-23-infty}. Thus \eqref{2026-10-09-lem32-i} implies  \eqref{2026-10-09-lem32-v}.

   Conversely, suppose  \eqref{2026-10-09-lem32-v} holds, $m=\min\{p,q\}$. Apply  
    \eqref{eq:  downward one-step identity 2} to $g_{m-1} (\DD_\alpha  f_1, \DD_\beta  f_2)$ with $m$ replaced by  $m-1$ and $f_1$ replaced by 
    $\DD_\alpha  f_1$ (this means that $p$ is replaced by $p-1$), to obtain
    \begin{align*}
0 &\equiv g_{m-1} (\DD_\alpha  f_1, \DD_\beta  f_2) \\
&=(q-m+1)
\DD_\beta g_{m-1}(\DD_\alpha  f_1,f_2)(z)
- m (z-\beta)g_{m}(\DD_\alpha  f_1,f_2)(z) \\
&= (q-m+1) \Big( (p+q-2m+1)g_{m-1}(\DD_\alpha  f_1,f_2)(z) + (\beta-z) \frac{d}{dz}g_{m-1}(\DD_\alpha  f_1,f_2)(z) \Big) \\
&\hspace{0.5cm}- m (z-\beta)g_{m}(\DD_\alpha  f_1,f_2)(z) ,
    \end{align*}
    where we used that $g_{m-1}(\DD_\alpha  f_1,f_2) \in \overline{\mathcal{P}}_{p+q-2m+1}$ and expanded the polar derivative $\DD_\beta$. Evaluating at $z=\beta$ and using that $q-m+1 \not=0$, we obtain
$$
g_{m-1}(\DD_\alpha  f_1,f_2)(\beta) = 0.
$$
Since this holds for all $ \beta  \in \C$, we see that $g_{m-1}(\DD_\alpha  f_1,f_2) \equiv 0$. By the equivalence between \eqref{2026-10-09-lem32-ii} and \eqref{2026-10-09-lem32-i}, we conclude $g_m(f_1, f_2) = g_{m-1}(f_1, f_2) \equiv 0$. Thus \eqref{2026-10-09-lem32-v} implies \eqref{2026-10-09-lem32-i}.
\end{proof}

\begin{lemma}
    \label{2026-07-21-lem}
    Let $f_1\in\overline{\mathcal P}_p$,
    $f_2\in\overline{\mathcal P}_q$ and
    $1\leq k\leq m\leq\min\{p,q\}$.
    Then the following statements are equivalent.
    \begin{enumerate}[label=(\roman*), ref=\roman*]
        \item \label{2026-10-09-lem33-i} $g_m(f_1,f_2)=\cdots=g_{m-k+1}(f_1,f_2)\equiv0$.
        \item \label{2026-10-09-lem33-ii} For every $\alpha_1,\ldots,\alpha_{k-1}\in\C^*$,
        $g_{m-k+1}(\DD_{\alpha_1,\ldots,\alpha_{k-1}}f_1,f_2)
        \equiv0$.
        \item \label{2026-10-09-lem33-iii} For every $h\in\overline{\mathcal P}_{k-1}$,
        $g_m(f_1,hf_2)\equiv0$, where  $hf_2 \in \overline{\mathcal P}_{q+k-1}$.
    \end{enumerate}
\end{lemma}

\begin{proof}
    The statement is trivial when $k = 1$. When $k \geq 2$, the equivalence between \eqref{2026-10-09-lem33-i}  and \eqref{2026-10-09-lem33-ii}  follows from applying parts \eqref{2026-10-09-lem32-i} and \eqref{2026-10-09-lem32-ii} in Lemma~\ref{lem: one-step equivalence polar} inductively: 
    \begin{align*}
         &g_{m}(f_1, f_2) = \cdots = g_{m-k+1}(f_1, f_2) \equiv 0 \\
         \iff& \text{for all $\alpha _1 \in \C^*$, }  g_{m-1}(\DD_{\alpha_1} f_1, f_2) = \cdots = g_{m-k+1}(\DD_{\alpha_1}f_1, f_2) \equiv 0 \\
         \iff& \text{for all $\alpha _1, \alpha _2 \in \C^*$, }  g_{m-2}(\DD_{\alpha _1,\alpha _2}f_1, f_2) = \cdots = g_{m-k+1}(\DD_{\alpha _1,\alpha _2}f_1, f_2) \equiv 0 \\
         & \cdots \\
         \iff& \text{for all $\alpha _1, \ldots, \alpha _{k-1} \in \C^*$, }g_{m-k+1}(\DD_{\alpha _1, \ldots, \alpha _{k-1}} f_2, f_1) \equiv 0.
    \end{align*}
    The equivalence between \eqref{2026-10-09-lem33-i}  and \eqref{2026-10-09-lem33-iii}  can be proved analogously using parts \eqref{2026-10-09-lem32-i} and \eqref{2026-10-09-lem32-iv} of Lemma~\ref{lem: one-step equivalence polar}.
\end{proof}

As a consequence, the next theorem shows that if $g_{m}(f_1, f_2) = \cdots = g_{m-k+1}(f_1, f_2) \equiv 0$, then every circular domain that contains the zeros of $f_2$ contains a zero of every $l$-th polar derivative of $f_2$, where $0 \leq l \leq k-1$.

\begin{theorem}
    \label{2026-09-03-thm}
     Let $f_1 \in \overline{\mathcal{P}}_p$, $f_2 \in \overline{\mathcal{P}}_q$ and $1 \leq k \leq m \leq \min \{p,q\}$. If $g_{m}(f_1, f_2) = \cdots = g_{m-k+1}(f_1, f_2) \equiv 0$, then for every $0 \leq l \leq k-1$ and $\alpha_1, \ldots, \alpha_l \in \C^*$, the zeros of $f_2$ and $\DD_{\alpha_1, \ldots, \alpha_l} f_1$ cannot be separated by a circular domain.
\end{theorem}

\begin{proof}
    We show the statement by downward induction on $l$. Let $K$ be a circular domain that contains the zeros of $f_2$. By Lemma~\ref{2026-07-21-lem} and the remark in the first paragraph of this section, $K$ contains a zero of every $k-1$-th polar derivative of $f_1$. Suppose $K$ contains a zero of every $l$-th polar derivative of $f_1$, for $1 \leq l \leq k-1$. Suppose there are $\alpha_1, \ldots, \alpha_{l-1} \in \C^*$, such that the zeros of $\DD_{\alpha_1, \ldots, \alpha_{l-1}} f_1$ are not in $K$. Then by Laguerre Theorem, for any $\alpha_l$ in $K$, the zeros of $\DD_{\alpha_1, \ldots, \alpha_l} f_1$ are not in $K$ either. This contradicts the induction hypothesis, and therefore $K$ must contain a zero of every $l-1$-th polar derivative of $f_1$.
\end{proof}

We now show that $k$-polarity can be characterized in terms of vanishing covariants. Lemma 5 in
\cite{[Goo62]} gives the following equivalent condition of $k$-polarity.

\begin{lemma}
\label{2026-07-16-lem1}
    Let $k \geq 2$ and $1 \leq s \leq k-1$. For $f_1, f_2 \in \overline{\mathcal{P}}_n$, $f_1$ and $f_2$ are $k$-polar if and only if $\DD_{u_1, \ldots, u_s} f_1$ and $\DD_{v_1, \ldots, v_s} f_2$ are $(k-s)$-polar in $\overline{\mathcal{P}}_{n-s}$ for arbitrary points $u_1, \ldots, u_s \in \C^*$ and $v_1, \ldots, v_s \in \C^*$.
\end{lemma}

When $p = q = n$, applying Lemma~\ref{lem: one-step equivalence polar} successively, we get an analogue of Lemma~\ref{2026-07-16-lem1}, which in particular gives the equivalence between $k$-polarity and the condition $g_{n-l+1}(f_1, f_2) \equiv 0$ for $1 \leq l \leq k$.

\begin{theorem}
    \label{thm: equivalence of k-polarity}
    Let $f_1,f_2\in\overline{\mathcal P}_n$ be nonzero, $1\leq k\leq n$ and $0 \leq s \leq k-1$. The following statements are equivalent.
    \begin{enumerate}[label=(\roman*), ref=\roman*]
        \item  \label{2026-10-09-i} The polynomials $f_1$ and $f_2$ are $k$-polar.
        \item \label{2026-10-09-ii} For all $\alpha _1, \ldots, \alpha _s, \beta _1, \ldots, \beta _s \in \C^*$, \begin{equation*}
            g_{n-s}(\DD_{\alpha _1, \ldots, \alpha _s} f_1, \DD_{\beta _1, \ldots, \beta _s} f_2) = \cdots = g_{n-k+1}(\DD_{\alpha _1, \ldots, \alpha _s} f_1, \DD_{\beta _1, \ldots, \beta _s} f_2) \equiv 0.
        \end{equation*}
        \item \label{2026-10-09-iii} $g_n(f_1,f_2) = g_{n-1}(f_1,f_2) = \cdots = g_{n-k+1}(f_1,f_2) \equiv 0$. \\[-0.2cm]
        \item \label{2026-10-09-iv} $\Omega^{n-k+1}(F_1(X_1, Y_1)F_2(X_2, Y_2)) \equiv 0$, where $F_1, F_2$, and $\Omega$ are defined in \eqref{2026-10-09-F12} and \eqref{2026-10-09-Omega}.
    \end{enumerate}
\end{theorem}

\begin{proof}
We show first the equivalence between \eqref{2026-10-09-iii} and \eqref{2026-10-09-ii}. 
When $k=1$, we get the already mentioned fact that $g_n(f_1,f_2) \equiv 0$ if and only if $f_1$ and $f_2$ are apolar.
When $s = 0$, statements \eqref{2026-10-09-iii} and \eqref{2026-10-09-ii} are identical, so suppose $s \geq 1$. The case $k=2$ and $s=1$ is identical to the equivalence between \eqref{2026-10-09-lem32-i} and 
\eqref{2026-10-09-lem32-iv} in Lemma~\ref{lem: one-step equivalence polar}, so suppose that $k \ge 3$. 

By the equivalence between \eqref{2026-10-09-lem32-i} and \eqref{2026-10-09-lem32-ii} in Lemma~\ref{lem: one-step equivalence polar} and then by the equivalence between \eqref{2026-10-09-lem32-i} and \eqref{2026-10-09-lem32-iii} in Lemma~\ref{lem: one-step equivalence polar}, we have
    \begin{align}
        & g_n(f_1, f_2) = \cdots = g_{n-k+1}(f_1, f_2) \equiv 0 \nonumber \\
       \iff& \text{for all $\alpha \in \C^*$, }  g_{n-1}(\DD_\alpha f_1, f_2) = \cdots = g_{n-k+1}(\DD_\alpha f_1, f_2) \equiv 0  \nonumber \\
       \iff& \text{for all $\alpha, \beta \in \C^*$, }  g_{n-2}(\DD_\alpha f_1, \DD_\beta f_2) = \cdots = g_{n-k+1}(\DD_\alpha f_1, \DD_\beta f_2) \equiv 0. \label{2026-10-09-equiv}
    \end{align}
    The equivalence between \eqref{2026-10-09-lem32-i} and \eqref{2026-10-09-lem32-v} in Lemma~\ref{lem: one-step equivalence polar} guarantees that $g_{n-1}(\DD_\alpha f_1, \DD_\beta f_2) \equiv 0$. Adding this to \eqref{2026-10-09-equiv}, we have
    \begin{align}
        \label{2026-07-24-eq1}
        & g_n(f_1, f_2) = \cdots = g_{n-k+1}(f_1, f_2) \equiv 0 \nonumber \\
       \iff& \text{for all $\alpha, \beta \in \C^*$, }  g_{n-1}(\DD_\alpha f_1, \DD_\beta f_2) = \cdots = g_{n-k+1}(\DD_\alpha f_1, \DD_\beta f_2) \equiv 0.
    \end{align}
Continuing in this way, after $s-1$ more applications of \eqref{2026-07-24-eq1}, we obtain
    \begin{align*}
        &g_n(f_1,f_2) = g_{n-1}(f_1,f_2) = \cdots = g_{n-k+1}(f_1,f_2) \equiv 0 \\ 
        \iff& \text{for } \alpha _1, \beta _1 \in \C^*, g_{n-l}(\DD_{\alpha _1}f_1, \DD_{\beta _1}f_2) \equiv 0 \text{ for } 1 \leq l \leq k-1 \\
        \iff& \text{for } \alpha _1, \alpha _2, \beta _1, \beta _2 \in \C^*, g_{n-l-1}(\DD_{\alpha _1,\alpha _2}f_1,\DD_{\beta _1,\beta _2} f_2) \equiv 0 \text{ for } 1 \leq l \leq k-2 \\
        & \cdots \\
        \iff& \text{for } \alpha _1, \ldots, \alpha _s, \beta _1, \ldots, \beta _s \in \C^*, g_{n-s+1-l}(\DD_{\alpha _1, \ldots, \alpha _s}f_1, \DD_{\beta _1, \ldots, \beta _s} f_2) \equiv 0 \text{ for } 1 \leq l \leq k-s.
    \end{align*}
This concludes the equivalence between \eqref{2026-10-09-iii} and \eqref{2026-10-09-ii}.

    In particular, when $s = k-1$, we get that \eqref{2026-10-09-iii} is equivalent to the statement that for all $\alpha _1, \ldots, \alpha _{k-1}$, $\beta _1, \ldots, \beta _{k-1} \in \C^*$, the polynomials $\DD_{\alpha _1, \ldots, \alpha _{k-1}} f_1$ and $\DD_{\beta _1, \ldots, \beta _{k-1}} f_2$ are apolar.  Applying Lemma~\ref{2026-07-16-lem1} with $s = k-1$, we get that \eqref{2026-10-09-ii} is equivalent to \eqref{2026-10-09-i}.
    
We now show that \eqref{2026-10-09-i} is equivalent to \eqref{2026-10-09-iv}. In order to apply formula \eqref{2026-10-09-Omega^m} with $m= n-k+1$, note that
\begin{align*}
     \frac{\partial^{m-j}}{\partial X_1^{m-j}} \frac{\partial^j}{\partial Y_1^j} F_1(X_1, Y_1) 
     &= \sum_{l=m-j}^{n-j} \binom{n}{l} a_l \frac{l!}{(l-m+j)!} \frac{(n-l)!}{(n-l-j)!} X_1^{l-m+j} Y_1^{n-l-j} \\
     &= \sum_{s=0}^{n-m} \binom{n}{m+s-j} a_{m+s-j} \frac{(m+s-j)!}{s!} \frac{(n-m-s+j)!}{(n-m-s)!} X_1^s Y_1^{n-m-s} \\
     &= \frac{n!}{(n-m)!} \sum_{s=0}^{n-m} \binom{n-m}{s} a_{m+s-j} X_1^s Y_1^{n-m-s},
\end{align*} 
and similarly
\begin{align*}
    \frac{\partial^{m-j}}{\partial Y_2^{m-j}} \frac{\partial^j}{\partial X_2^j} F_2(X_2, Y_2) 
    &= \frac{n!}{(n-m)!} \sum_{h=0}^{n-m} \binom{n-m}{h} b_{h+j} X_2^h Y_2^{n-m-h}.
\end{align*}
Substituting in \eqref{2026-10-09-Omega^m} with $m= n-k+1$, we have
\begin{align*}
    &\Omega^{n-k+1} (F_1(X_1,Y_1)F_2(X_2,Y_2)) =  \left(\frac{n!}{(k-1)!}\right)^2 \\ 
    &\times \sum_{s,h = 0}^{k-1}   
    \binom{k-1}{s} \binom{k-1}{h} \Bigg( \sum_{j=0}^{n-k+1} (-1)^j   \binom{n-k+1}{j}  a_{n-k+1+s-j} b_{h+j} \Bigg) X_1^s Y_1^{k-1-s} X_2^h Y_2^{k-1-h}.
\end{align*}
The inside sums are all zeros, precisely when 
$f_1$ and $f_2$ are $k$-polar, see Definition~\ref{2026-07-02-defn}.   
 
\end{proof}

\section{Polar convexity and the location of the zeros of the covariant}
\label{2026-08-14-sec}

The goal of this section is to significantly strengthen Theorem~\ref{thm: thm 6 in Obreshkov1} on the location of the zeros of the covariant $g_m(f_1, f_2)$. This is accomplished in Theorem~\ref{2026-07-24-mainthm}. In order to formulate it we need to introduce the language of polar convexity.  We have tried our exposition to be self-contained as much as possible. For more information on polar convexity see \cite{[BS25]}. 

Let $\hat{\R}^n\Def \R^n \cup \{\infty\}$ be the one-point compactification of $\R^n$. Half spaces and hyperplanes are assumed to contain $\infty$. For $\beta \in \R^n$ and $r > 0$, let $B(\beta, r) \subset \R^n$ denote the open ball with centre $\beta$ and radius $r$. 
A \textit{non-degenerate spherical domain}, open or closed, is a ball in $\R^n$, or a complement of such in 
$\hat{\R}^n$ or a half space together with $\infty$. The singleton sets, $\hat{\R}^n$, and the empty set are considered  \textit{degenerate spherical domains}. For short we say spherical domain to indicate a non-degenerate one. A \textit{circular domain} is a spherical domain in $\hat{\R}^2 \cong \C^*$.
Any closed spherical domain $K$ has the representation 
\begin{equation*}
    K = \{ x \in \hat{\R}^n: K(x) \leq 0 \},
\end{equation*}
where, abusing notation, we define
\begin{equation*}
   K(x) = \begin{cases}
        \alpha \abs{x}^2 + 2 \langle \beta, x \rangle + \gamma & x \in \R^n, \\
        \alpha & x = \infty
    \end{cases}
\end{equation*}
for some $\alpha \in \{ -1, 0, 1 \}$, $\beta \in \R^n$, and $\gamma \in \R$. Let $\Delta \Def \abs{\beta}^2 - \alpha \gamma$. The following table summarizes the various possibilities for $K$. 

\begin{table}[htbp]
    \centering
    \renewcommand{\arraystretch}{1.35}
    \begin{tabular}{c c l l}
        \hline
        $\alpha$ & Condition & $K$ & Type \\
        \hline
        $1$ & $\Delta>0$
        & $\operatorname{cl}{B}(-\beta,\sqrt{\Delta})$
        & A closed bounded ball \\

        $1$ & $\Delta=0$
        & $\{-\beta\}$
        & A singleton set \\

        $1$ & $\Delta<0$
        & $\varnothing$
        & The empty set \\
        \hline

        $0$ & $\Delta>0$
        & $\bigl\{x\in\mathbb{R}^n:
          2\langle\beta,x\rangle+\gamma\leq 0\bigr\}
          \cup\{\infty\}$
        & A closed half-space \\

        $0$ & $\Delta=0,\ \gamma>0$
        & $\{\infty\}$
        & A singleton set \\

        $0$ & $\Delta=0,\ \gamma\leq 0$
        & $\widehat{\mathbb{R}}^n$
        & The whole space \\

        $0$ & $\Delta<0$
        & \multicolumn{2}{l}{Impossible} \\
        \hline

        $-1$ & $\Delta>0$
        & $\widehat{\mathbb{R}}^n
          \setminus B(\beta,\sqrt{\Delta})$
        & The closed exterior of a bounded ball \\

        $-1$ & $\Delta=0$
        & $\widehat{\mathbb{R}}^n$
        & The whole space \\

        $-1$ & $\Delta<0$
        & $\widehat{\mathbb{R}}^n$
        & The whole space \\
        \hline
    \end{tabular}
\end{table}
Thus, $K$ is non-degenerate precisely when $\Delta > 0$.
In particular, if there are distinct $x, y, z \in \hat{\R}^n$, such that $K(x), K(y) \leq 0$ and $K(z) > 0$, then $K$ is a non-degenerate spherical domain.

For two closed spherical domains $K$, $L$ and constants $a, b \in \R$, we let 
$$
aK+bL \Def \{x \in \hat{\R}^n : a K(x)+b L(x) \leq 0\}.
$$ 
Clearly $aK+bL$ is a closed spherical domain, but possibly degenerate. 


Define $(\cdot)^*: \hat{\R}^n \to \hat{\R}^n$ by $z^*:= z/\|z\|^2$ with $0^*=\infty$ and $\infty^*=0$. Geometrically, this is the reflection of $z$ across the unit sphere, centered at the origin.
For $u \in \hat{\R}^n$, let $T_u : \hat{\R}^n \to \hat{\R}^n$ denote the M\"obius transform 
\begin{equation*}
T_u(z) := u + (z-u)^*.
\end{equation*} 
A M\"obius transform on $\hat{\R}^n$ is a finite composition of reflections across spheres or hyperplanes. In particular translations and rotations are M\"obius transformations and $T_u(z)$ is the reflection of $z$ across the unit sphere with center $u$. An important property is that M\"obius transformations map spherical domains to spherical domains. See \cite[Section 3]{[Bea95]} for more information.

For distinct points $u, a, b \in  \hat{\R}^n$, let $\operatorname{arc}_u[a,b]$ be the arc of the unique circle containing $u, a, b$, with endpoints $a$ and $b$ that does not contain $u$. It can be shown that if $u$ converges to $\infty$, then 
$\operatorname{arc}_u[a,b]$ converges to $\{ta + (1-t)b : t \in [0,1]\}$, see \cite[Lemma 2.1]{[BS25]}.
If $u \in \{a,b\}$, then define $\operatorname{arc}_u[a,b] := \{a,b\}$.  
A set $V \subseteq  \hat{\R}^n$ is called {\it $u$-convex} if for all distinct $a, b \in V$, 
$\operatorname{arc}_u[a,b] \subseteq V$. In particular, a $\infty$-convex set is the same as a convex set in the usual sense. For $U \subseteq  \hat{\R}^n$, a set $V \subseteq \hat{\R}^n$ is called {\it $U$-convex} if  $V$ is $u$-convex for all $u \in U$. For a set $V \subseteq \hat{\R}^n$, we define $\operatorname{conv}_U V$ to be the smallest $U$-convex set containing $V$. If $V$ is $u$-convex for some $u \in \hat{\R}^n$, then we say that $u$ is a 
 {\it pole} of $V$. A spherical domain $K$ is $u$-convex for all $u \in \operatorname{cl}(K^c)$, see \cite[Example 3.8]{[BS25]}. If $\infty \in U$, then $\operatorname{conv}_U V$ is a convex set in the ordinary sense. Since a M\"obius transformation $T$ preserves circles, one can see that $T(\operatorname{conv}_U V) = \operatorname{conv}_{T(U)} T(V)$.  Note that if $V$ is $u$-convex and $u \in \operatorname{int}(\operatorname{cl}(V))$, then $T_u(\operatorname{cl}(V))$ is a convex set that contains a neighborhood of $\infty$, implying that $T_u(\operatorname{cl}(V)) = \hat{\R}^n$ and thus 
 $\operatorname{cl}(V) = \hat{\R}^n$. 

 For a spherical domain $K$, we say that $K$ \textit{separates} $V$ from $U$ if $V \subseteq K$ and $U \subseteq K^c$, and we say that $K$ \textit{weakly separates} $V$ from $U$ if $V \subseteq K$ and $U \subseteq \operatorname{cl}(K^c)$.  The property that $U$ and $V$ can be separated by a spherical domain is symmetric with respect to the sets. But if a closed spherical domain $K$ separates $V$ from $U$, then there may not be a closed spherical domain separating $U$ from $V$. Indeed, let $K$ be a closed spherical domain and let $V:=K$ and $U:=K^c$.  In the case where both $U$ and $V$ are nonempty and finite, the property that $U$ and $V$ can be separated by a closed spherical domain is symmetric with respect to the sets. In the same case, $V$ can be separated from $U$ by closed spherical domains if and only if $V$ can be separated from $U$ by any spherical domain.

 We consider the following two collections of closed spherical domains:
\begin{align*}
    \mathcal{C}_{\operatorname{w}}(U,V) \Def \{ K \text{ closed spherical domain} : \text{$K$ weakly separates $V$ from $U$}\},
\end{align*} and 
\begin{align*}
     \mathcal{C}(U,V) \Def \{ K \text{ closed spherical domain} : \text{$K$ separates $V$ from $U$}\}.
\end{align*}

\begin{lemma}
\label{2026-08-03-lemma}
Let $A$ be a $u$-convex set and $K$ be a closed spherical domain, such that $A \subseteq K$. If $u \in \operatorname{int}(K)$, then we can find a closed spherical domain $K' \subseteq K$, such that $A \subseteq K'$ and $u \in \partial K'$.
\end{lemma}

\begin{proof}
   Let $K_0 \Def T_{u}(K)$ and $A_0 \Def T_{u}(A)$. Then $A_0$ is convex. Since $T_{u}(u) = \infty$, $K_0 = \operatorname{cl}(B^c)$, where $B = T_u(\operatorname{cl}(K^c))$ is a closed bounded spherical domain. Since the interiors of $B$ and $A_0$ are disjoint, we can apply the hyperplane separation theorem to find a closed affine half space $H$, such that $A_0 \subseteq H$ and $B \subseteq \operatorname{cl}(H^c)$. So $H \subseteq K_0$. Define $K' \Def T^{-1}_u (H)$, then we have $K' \subseteq K$, $A \subseteq K'$ and $u \in \partial K'$.
\end{proof}

\begin{lemma} \label{lem: Weak Spherical Separation}
    Let $U$ be nonempty and finite. Then for every $x \notin \operatorname{cl}(\operatorname{conv}_U V)$ there is a closed spherical domain $K \in \mathcal{C}_{\operatorname{w}}(U,V)$, such that $x \notin K$. 
\end{lemma}

\begin{proof}
    Let $u_0 \in U$. Then $T_{u_0} (x) \not\in T_{u_0} (\operatorname{cl}(\operatorname{conv}_U V)) = \operatorname{cl}(\operatorname{conv}_{T_{u_0}(U)} T_{u_0}(V))$ is closed and convex. By the hyperplane separation theorem, we can find a closed half space $H$, such that $T_{u_0} (\operatorname{cl}(\operatorname{conv}_U V)) \subseteq H$ and 
    $T_{u_0} (x) \in H^c$. Let $K_0 \Def T_{u_0}^{-1}(H)$. Then $K_0$ is a closed spherical domain, such that $u_0 \in \partial K_0$, because $\infty \in \partial H$, and   $\operatorname{cl}(\operatorname{conv}_U V) \subseteq K_0$ and $x \notin K_0$. If $K_0 \in \mathcal{C}_{\operatorname{w}}(U,V)$, we are done. Otherwise, there is a $u_1 \in \operatorname{int}(K_0)$. Apply Lemma~\ref{2026-08-03-lemma} with $A = \operatorname{cl}(\operatorname{conv}_U V)$, $u = u_1$ and $K = K_0$, to find a closed spherical domain $K_1 \subseteq K_0$, such that $\operatorname{cl}(\operatorname{conv}_U V) \subseteq K_1$, $u_0, u_1 \in \operatorname{cl}(K_1^c)$ and $x \notin K_1$. One can apply the lemma repeatedly to find $K_2, K_3, \ldots, K_n$ until the interior of $K_n$ does not contain poles in $U$.
\end{proof}

For a collection of sets $\mathcal{F}$, denote $\bigcap \mathcal{F} \Def \bigcap_{S \in \mathcal{F}} S$.

\begin{lemma} \label{lem: Weak Spherical Approximation}
    Let $U$ be nonempty and finite. 
    \begin{enumerate}[label=(\roman*), ref=\roman*]
        \item \label{2026-10-09-lem43-i} If $\mathcal{C}_{\operatorname{w}}(U,V) \neq \varnothing$, then $\operatorname{cl}(\operatorname{conv}_U V) = \bigcap\mathcal{C}_{\operatorname{w}}(U,V)$.
        \item \label{2026-10-09-lem43-ii} $\mathcal{C}_{\operatorname{w}}(U,V) = \varnothing$ if and only if $\operatorname{cl}(\operatorname{conv}_U V) = \hat{\R}^n$.
    \end{enumerate}
\end{lemma}

\begin{proof}
    \eqref{2026-10-09-lem43-i}  Take a $K \in\mathcal{C}_{\operatorname{w}}(U,V)$.
       Since the set of all poles of $K$ is $\operatorname{cl}(K^c)$ and $U \subseteq \operatorname{cl}(K^c)$, $K$ is $U$-convex. Since $V \subseteq K$, we have $\operatorname{conv}_U V \subseteq K$, hence $\operatorname{cl}(\operatorname{conv}_U V) \subseteq K$, for every $K \in\mathcal{C}_{\operatorname{w}}(U,V)$ and consequently $\operatorname{cl}(\operatorname{conv}_U V) \subseteq \bigcap\mathcal{C}_{\operatorname{w}}(U,V)$. On the other hand, if $x \notin \operatorname{cl}(\operatorname{conv}_U V)$, then by Lemma \ref{lem: Weak Spherical Separation} there is a $K \in\mathcal{C}_{\operatorname{w}}(U,V)$, such that $x \notin K$, implying that $x \notin \bigcap\mathcal{C}_{\operatorname{w}}(U,V)$. 

    \eqref{2026-10-09-lem43-ii}  If $\mathcal{C}_{\operatorname{w}}(U,V) \neq \varnothing$, then $\operatorname{cl}(\operatorname{conv}_U V) = \bigcap\mathcal{C}_{\operatorname{w}}(U,V)$ and hence $\operatorname{cl}(\operatorname{conv}_U V) \neq \hat{\R}^n$. Conversely, if $\operatorname{cl}(\operatorname{conv}_U V) \neq \hat{\R}^n$, then, by Lemma~\ref{lem: Weak Spherical Separation}, for $x \notin \operatorname{cl}(\operatorname{conv}_U V)$ we can find $K \in\mathcal{C}_{\operatorname{w}}(U,V)$, such that $x \notin K$, hence $\mathcal{C}_{\operatorname{w}}(U,V) \neq \varnothing$.
\end{proof}

An immediate consequence of Lemma~\ref{lem: Weak Spherical Approximation} is the following criterion showing when $\operatorname{conv}_U V$ is closed.

\begin{corollary}
    \label{2026-07-30-cor}
      Let $U$ be nonempty and finite. Then $\operatorname{conv}_U V$ is closed in $\hat{\R}^n$ if and only if for every $x \notin \operatorname{conv}_U V$ we can find a $K \in\mathcal{C}_{\operatorname{w}}(U,V)$, such that $x \notin K$.
\end{corollary} 

We need analogues of  Lemma~\ref{lem: Weak Spherical Separation} and Lemma~\ref{lem: Weak Spherical Approximation} when $V$ can be separated from $U$.

\begin{lemma} \label{lem: Strong Spherical Separation}
    Let $U$ be nonempty and finite and suppose there is a closed spherical domain $L$ that separates $V$ from $U$. Then for every $x \notin \operatorname{cl}(\operatorname{conv}_U V)$ there is a closed spherical domain $K \in \mathcal{C}(U,V)$, such that $x \notin K$.
\end{lemma}

\begin{proof} 
    By applying the transformation $T_x$, we can assume without loss of generality $x = \infty$. By Lemma~\ref{lem: Weak Spherical Separation}, we can choose $K_0 \in \mathcal{C}_{\operatorname{w}}(U,V)$, such that $x \notin K_0$, that is, $K_0$ is a closed bounded ball. Since $K_0(\infty) > 0$, we can choose $\epsilon > 0$ small, such that with $K(x) \Def K_0(x) + \epsilon L(x)$, we have $K(\infty) > 0$, and $K$ is still a closed bounded ball. By definition,  for all $v \in V$, we have $K(v) = K_0(v) + \epsilon L(v) \leq 0$ and for all $u \in U$, we have $K(u) = K_0(u) + \epsilon L(u) \geq \epsilon L(u) > 0$. Hence $K \in \mathcal{C}(U, V)$.
\end{proof}


\begin{lemma}
    \label{2026-07-30-lem}
    Let $U$ be nonempty and finite and let $\mathcal{C}(U,V) \neq \varnothing$, then $\operatorname{cl}(\operatorname{conv}_U V) = \bigcap \mathcal{C}(U,V)$. 
\end{lemma}

\begin{proof}
   The argument is similar to the one in the proof of Lemma~\ref{lem: Weak Spherical Approximation} \eqref{2026-10-09-lem43-i}.
\end{proof}

We remark that if $U$ and $V$ are nonempty and finite, then $\operatorname{conv}_U V$ is closed in $\hat{\R}^n$. 
Indeed, by \cite[Theorem 6.7]{[BS25]}, if $\operatorname{conv}_U V$ has nonempty interior, then for every $x \notin \operatorname{conv}_U V$, there is $K \in \mathcal{C}_{\operatorname{w}}(U,V)$, such that $x \notin K$. By Corollary~\ref{2026-07-30-cor}, $\operatorname{conv}_U V$ is closed. If $\operatorname{conv}_U V$ has empty interior, then by \cite[Remark 6.10]{[BS25]}, $\operatorname{conv}_U V$ has nonempty interior in a $k$-sphere $S$ or a $k$-dimensional affine subspace with $\infty$, for some $k < n$. (A $k$-sphere in $\R^n$ is the intersection of a $(k + 1)$-dimensional affine subspace
with an $(n-1)$-sphere.) We can apply \cite[Theorem 6.7]{[BS25]} to $\operatorname{conv}_U V$ in that $S$, and hence $\operatorname{conv}_U V$ is closed in $S$. Since $S$ is closed, it follows that $\operatorname{conv}_U V$ is closed in $\hat{\R}^n$. Hence if $U$ and $V$ can be separated by circular domains, then $\operatorname{conv}_U V = \bigcap \mathcal{C}(U,V)$.

\begin{lemma} \label{lem: double spherical separation}
    Let $U, V$ be nonempty finite sets that can be separated by a spherical domain. Then for every $x \notin \operatorname{conv}_U V \cup \operatorname{conv}_V U$, there are disjoint closed spherical domains $K_U$ and $K_V$, such that $K_U \in \mathcal{C}(V,U)$, $K_V \in \mathcal{C}(U,V)$, and $x \notin K_U \cup K_V$. 
\end{lemma}

\begin{proof}
    Since $U$ and $V$ are finite, there is a closed spherical domain that separates $U$ from $V$ and by symmetry another one that separates $V$ from $U$. By applying the transformation $T_x$, we can assume without loss of generality that $x = \infty$. Since $\operatorname{conv}_U V$ and $\operatorname{conv}_V U$ are both closed sets, by Lemma~\ref{lem: Strong Spherical Separation} there are $L_U \in \mathcal{C}(V,U)$ and $L_V \in \mathcal{C}(U,V)$, such that $\infty \notin L_U \cup L_V$. In other words, $L_U$ and $L_V$ are closed bounded balls. 
    Since $L_U$ and $L_V$ are not concentric, by definition the set
    \begin{equation*}
        H \Def \{ y : L_U(y) - L_V(y) = 0 \}
    \end{equation*}
    is a hyperplane. Since for all $u \in U$, $L_U(u) - L_V(u) < 0$ and for all $v \in V$, $L_U(v) - L_V(v) > 0$. Therefore, $U$ and $V$ lie strictly on the two sides of $H$. 
    
    It is sufficient to find closed balls $K_U$ and $K_V$ that lie strictly on two sides of $H$ and contain $U$ and $V$ respectively and do not contain $x = \infty$. Assume without loss of generality that 
    \begin{equation*}
        H = \{ y : y_1 = 0 \}.
    \end{equation*} 
    Since $U$ and $V$ are finite, we can choose a small $\delta > 0$, such that 
    \begin{align*}
        U \subseteq \{ y : y_1 \leq -\delta \} \,\,\,
\mbox{    and  } \,\,\,
        V \subseteq \{ y : y_1 \geq \delta \}.
    \end{align*} 
    Let $M > 0$ be large, such that $\abs{y} \leq M$ for all $y \in U \cup V$. Let $R > \delta/2$ be large, such that 
    \begin{equation*}
        M^2 \leq R \delta + \frac{\delta^2}{4}.
    \end{equation*} 
    Now define 
    \begin{align*}
        K_U \Def \operatorname{cl}(B(-Re_1, R - \delta/2)) \,\,\,
\mbox{    and  } \,\,\,
        K_V \Def \operatorname{cl}(B(Re_1, R - \delta/2)),
    \end{align*} 
    where $e_1 = (1, 0, \ldots, 0)$. Then $K_U$ and $K_V$ are disjoint since 
    \begin{equation*}
        ( R - \delta/2) + ( R - \delta/2) = 2R - \delta < 2R = \abs{-Re_1 - Re_1},
    \end{equation*} 
    and $U \subseteq K_U$ since for all $u \in U$, we have
    \begin{equation*}
        \abs{u + Re_1}^2 = \abs{u}^2 + 2Ru_1 + R^2 \leq M^2 - 2R\delta + R^2 \leq \frac{\delta^2}{4} -R\delta + R^2 = \left(\frac{\delta}{2} - R\right)^2.
    \end{equation*} 
    By a similar argument, we have $V \subseteq K_V$.
\end{proof}

 We now strengthen Theorem~\ref{thm: thm 6 in Obreshkov1}  using the language of polar convexity. 
 Let $Z(f)$ denote the set of the zeros of the polynomial $f$. 

\begin{theorem}
\label{2026-07-24-mainthm}
    Let $f_1 \in \overline{\mathcal{P}}_p$ and $f_2 \in \overline{\mathcal{P}}_q$. If $Z(f_1)$ and $Z(f_2)$ can be separated by a circular domain, then $g_m(f_1, f_2)$ has $p-m$ zeros in $\operatorname{conv}_{Z(f_2)}Z(f_1)$ and $q-m$ zeros in $\operatorname{conv}_{Z(f_1)}Z(f_2)$.
\end{theorem}

\begin{proof}
    Let $z \notin \operatorname{conv}_{Z(f_2)}Z(f_1) \cup \operatorname{conv}_{Z(f_1)}Z(f_2)$. By Lemma~\ref{lem: double spherical separation}, there are disjoint closed circular domains $K_1, K_2$, such that $K_1 \in \mathcal{C}(Z(f_2), Z(f_1))$, $K_2 \in \mathcal{C}(Z(f_1), Z(f_2))$ and $z \notin K_1 \cup K_2$. By Theorem~\ref{thm: thm 6 in Obreshkov1}, $z$ cannot be a zero of $g_m(f_1, f_2)$. Therefore all zeros of $g_m(f_1, f_2)$ lie in $\operatorname{conv}_{Z(f_2)}Z(f_1) \cup \operatorname{conv}_{Z(f_1)}Z(f_2)$. Since $\operatorname{conv}_{Z(f_2)}Z(f_1) \subseteq K_1$ and $\operatorname{conv}_{Z(f_1)}Z(f_2) \subseteq K_2$, by Theorem~\ref{thm: thm 6 in Obreshkov1} again, it follows that $\operatorname{conv}_{Z(f_2)}Z(f_1)$ has $p-m$ zeros, and $\operatorname{conv}_{Z(f_1)}Z(f_2)$ has $q-m$ zeros.
\end{proof}

In general, $\operatorname{conv}_{Z(f_2)} Z(f_1)$ and $\operatorname{conv}_{Z(f_1)} Z(f_2)$ are smaller than circular domains that separate the zeros of $f_1$ and $f_2$. The following examples illustrate this.

\begin{figure}[h]
    \centering

    \begin{subfigure}{0.35\textwidth}
        \centering
        \includegraphics[width=\textwidth]{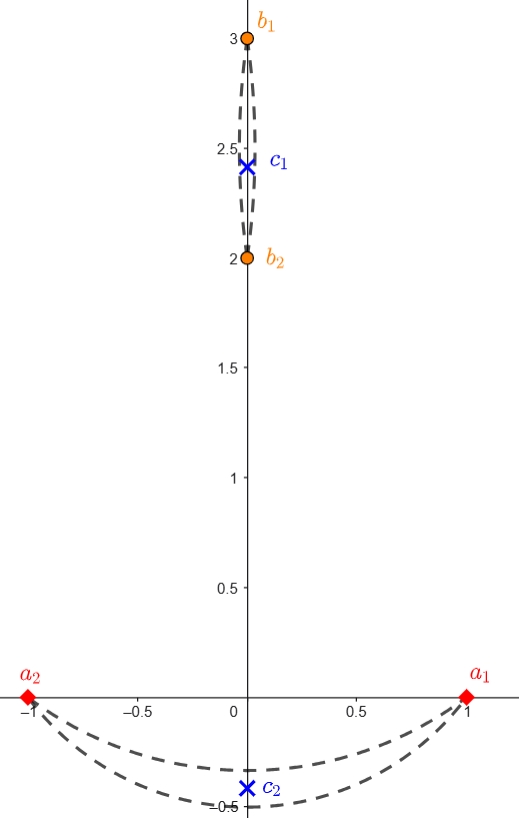}
        \caption{Example~\ref{polar obreshkov illustration}(i)}
        \label{fig:first}
    \end{subfigure}
    \hfill
    \begin{subfigure}{0.35\textwidth}
        \centering
        \includegraphics[width=\textwidth]{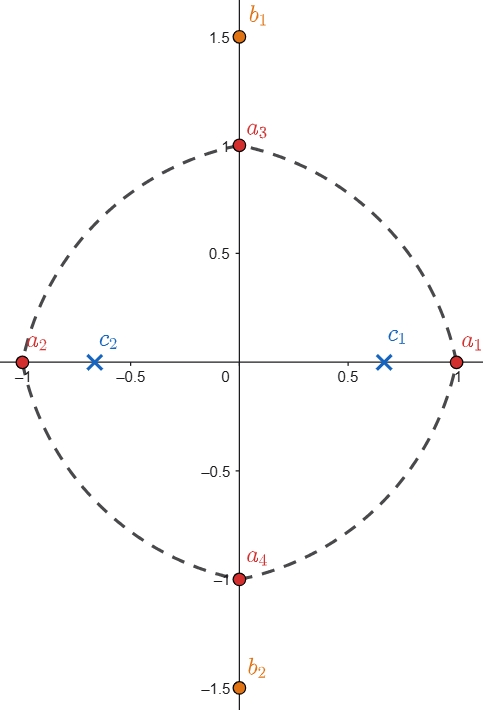}
        \caption{Example~\ref{polar obreshkov illustration}(ii)}
        \label{fig:second}
    \end{subfigure}
    \hfill
    \begin{subfigure}{0.2\textwidth}
        \centering
        \includegraphics[width=\textwidth]{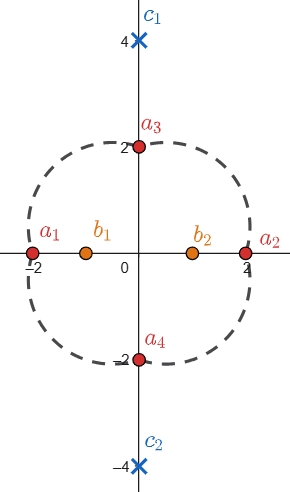}
        \caption{Example~\ref{polar obreshkov illustration}(iii)}
    \label{fig:third}
    \end{subfigure}

    \caption{The points $a_1, \ldots, a_4$ are zeros of $f_1$, $b_1, b_2$ are zeros of $f_2$ and $c_1, c_2$ are zeros of $g_1(f_1, f_2)$. On Figure~\ref{fig:first}  the bounded areas determined by the dashed lines are the convex hulls $\operatorname{conv}_{Z(f_2)} Z(f_1)$ and $\operatorname{conv}_{Z(f_1)} Z(f_2)$ are. On Figure~\ref{fig:second} the  bounded area determined by dashed lines is $\operatorname{conv}_{Z(f_2)} Z(f_1)$. On Figure~\ref{fig:third} the 
    unbounded area determined by dashed lines is $\operatorname{conv}_{Z(f_2)} Z(f_1)$.}
    \label{fig:g_m_example}
\end{figure}

\begin{example} \label{polar obreshkov illustration}
See Figure~\ref{fig:g_m_example} for illustration of the following examples.
    
    \begin{enumerate}
        \item[(i)] Let $f_1(z) \Def (z-1)(z+1)$ and $f_2(z) \Def (z-2i)(z-3i)$. Then the zeros of $g_1(f_1, f_2)$ are $i(1 \pm \sqrt{2})$. It follows that $i(1 + \sqrt{2}) \in \operatorname{conv}_{Z(f_2)}Z(f_1)$ and $i(1 - \sqrt{2}) \in \operatorname{conv}_{Z(f_1)}Z(f_2)$. The polar convex hull $\operatorname{conv}_{Z(f_2)}Z(f_1)$ is much smaller than the circular domains that separates $Z(f_1)$ from $Z(f_2)$, and same for the polar convex hull $\operatorname{conv}_{Z(f_1)}Z(f_2)$ and the circular domains that separates $Z(f_1)$ from $Z(f_2)$. 
        \item[(ii)] Let $f_1(z) \Def (z-1)(z+1)(z-i)(z+i)$ and $f_2(z) \Def (z-3i/2)(z+3i/2)$. The zeros of $f_1$ and $f_2$ can be separated by the closed unit disk. The zeros of $g_2(f_1, f_2)$ are $\pm 2/3$, and it follows that $\pm 2/3 \in \operatorname{conv}_{Z(f_2)}Z(f_1)$. In this case, the polar convex hull $\operatorname{conv}_{Z(f_2)}Z(f_1)$ is close to the unit disk, but still smaller than it.
        \item[(iii)] Let $f_1(z) \Def (z-2)(z+2)(z-2i)(z+2i)$ and $f_2(z) \Def (z-1)(z+1)$. The zeros of $f_1$ and $f_2$ can be separated by the closed unit disk. The zeros of $g_2(f_1, f_2)$ are $\pm 4i$, and they are in $\operatorname{conv}_{Z(f_2)}Z(f_1)$. In this case, the polar convex hull $\operatorname{conv}_{Z(f_2)}Z(f_1)$ is unbounded. 
    \end{enumerate}
\end{example}

If $U$ and $V$ are sets that are on a circle and can be separated by a circular domain, then $\operatorname{conv}_U V$ is the arc of the circle with endpoints in $V$, which contains $V$ but not $U$. 
Hence we get the following corollary that does not seem to follow directly from Theorem~\ref{thm: thm 6 in Obreshkov1}.

\begin{corollary}
Let $f_1 \in \overline{\mathcal{P}}_p$ and $f_2 \in \overline{\mathcal{P}}_q$. 
    If $Z(f_1)$ and $Z(f_2)$ lie on a circle and can be separated by a circular domain, then  $g_m(f_1, f_2)$ 
   has $p-m$ zeros on the arc with endpoints in $Z(f_1)$, which contains $Z(f_1)$ but not $Z(f_2)$ and $q-m$ zeros on the arc with endpoints in $Z(f_2)$, which contains $Z(f_2)$ but not $Z(f_1)$.
\end{corollary}

However, the corollary is no longer true if $Z(f_1)$ and $Z(f_2)$ cannot be separated by a circular domain.

\begin{example}
    Let $f_1(z) \Def z^2-1$ and $f_2(z) \Def z^2+1$. Then the zeros of $f_1$ and $f_2$ lie on the unit circle, and $\operatorname{conv}_{Z(f_2)} Z(f_1) \cup \operatorname{conv}_{Z(f_1)} Z(f_2)$ is also the unit circle. So $Z(f_1)$ and $Z(f_2)$ cannot be separated by a circular domain. We have 
    \begin{equation*}
        g_1(f_1, f_2)(z) = -8z,
    \end{equation*} 
    so the zeros of $g_1$ in $\overline{\mathcal{P}}_2$ are $0$ and $\infty$, and neither of them lie on the unit circle.
\end{example}

\section{Appendix}

This section contains several technical lemmas. Recall that we defined \begin{equation*}
        P_z(u) \Def (u-z)^{q-m}\DD_z^{p-m}f_1(u).
    \end{equation*}

\begin{lemma}
\label{2026-07-13-lemma1}
For any $z \in \C$, we have the representations
\begin{equation}
        \label{P_u in covariant}
        P_z(u) = \frac{1}{m!} \sum_{j=0}^{p-m} (-1)^j\binom{p-m}{j} (p-j)! (u-z)^{q-m+j} f_1^{(j)}(u)
    \end{equation}
and 
\begin{equation*}
             P_z(u) = (-1)^{p-m} \frac{(p-m)!(q-m)!}{(p+q-2m)!} g_{p-m}((u-z)^{p+q-2m}, f_1(u)).
    \end{equation*}
\end{lemma}

\begin{proof}
By \eqref{eq: D_u_1, ..., u_m as transvectant, alt}, with $f_2$ replaced by $f_1$, $q$ by $p$, and $m$ by $p-m$, we have
    \begin{align*}
        \DD_z^{p-m} f_1(u) &= (-1)^{p-m} \sum_{j=0}^{p-m} (-1)^j \binom{p-j}{p-m-j} f_1^{(j)}(u) ((z-u)^{p-m})^{(p-m-j)} \\
       &= (-1)^{p-m} \sum_{j=0}^{p-m} (-1)^j \binom{p-j}{p-m-j} f_1^{(j)}(u) (-1)^{p-m-j} \frac{(p-m)!}{j!} (z-u)^j \\
       &= \frac{1}{m!} \sum_{j=0}^{p-m} \binom{p-m}{j} (p-j)!(z-u)^j f_1^{(j)}(u).
    \end{align*}
    Replace $(z-u)^j$ with $(-1)^j (u-z)^j$ and multiply by $(u-z)^{q-m}$, to get \eqref{P_u in covariant}.
 
 For the second representation, we use \eqref{eq: alt g_m} in which we replace $m$ by $p-m$, $p$ by $p+q-2m$, and $q$ by $p$:
   \begin{align*}
       g_{p-m}(&(u-z)^{p+q-2m}, f_1(u)) \\
       &= (-1)^{p-m} \sum_{j=0}^{p-m} (-1)^j \binom{p-j}{p-m-j} \binom{q-m+j}{j}  f_1^{(j)}(u) 
       \big((u-z)^{p+q-2m} \big)^{(p-m-j)} \\
       &= (-1)^{p-m} \sum_{j=0}^{p-m} (-1)^j \binom{p-j}{p-m-j} \binom{q-m+j}{j} f_1^{(j)}(u) \frac{(p+q-2m)!}{(q-m+j)!} (u-z)^{q-m+j}  \\
       &= (-1)^{p-m} \frac{(p+q-2m)!}{(q-m)!} \sum_{j=0}^{p-m} (-1)^j \binom{p-j}{p-m-j} \frac{1}{j!} (u-z)^{q-m+j} f_1^{(j)}(u) \\
       &= (-1)^{p-m} \frac{(p+q-2m)!}{(p-m)!(q-m)!} \frac{1}{m!} \sum_{j=0}^{p-m} (-1)^j \binom{p-m}{j} (p-j)! (u-z)^{q-m+j} f_1^{(j)}(u) \\
       &= (-1)^{p-m} \frac{(p+q-2m)!}{(p-m)!(q-m)!} P_z(u),
   \end{align*}
   where the last equality used \eqref{P_u in covariant}.
\end{proof}

\begin{lemma}
\label{2026-07-09-lemma1}
When $0 \leq l \leq m$, we have
    \begin{equation} 
    \label{eq: P_u^{(n-k+l)} and f^{(l)} at u} 
    P_z^{(q-m+l)}(z) = (p-m)!(q-m)! \binom{p-l}{m-l} \binom{q-m+l}{l} f_1^{(l)}(z). 
    \end{equation} 
    \end{lemma}
    
\begin{proof}    
 By Leibniz's rule, when $0 \leq j \leq l$, we have
    \begin{align*} 
   \left. ((u-z)^{q-m+j} f_1^{(j)}(u))^{(q-m+l)} \right|_{u=z} &= \left. \sum_{t = 0}^{q-m+l} \binom{q-m+l}{t} ((u-z)^{q-m+j})^{(t)} \right|_{u=z} \cdot f_1^{(j+q-m+l-t)}(z) \\ 
    &= \binom{q-m+l}{q-m+j} (q-m+j)! f_1^{(l)}(z) \\ 
    &= \frac{(q-m+l)!}{(l-j)!} f_1^{(l)}(z). 
    \end{align*} 
Analogously, one sees that the derivative $((u-z)^{q-m+j} f_1^{(j)}(u))^{(q-m+l)}$ vanishes at $u = z$ when $j > l$.
 Differentiating \eqref{P_u in covariant} $q-m+l$ times and substituting the above, we get 
    \begin{align*} 
    P_z^{(q-m+l)}(z) &= \frac{(q-m+l)!}{m!} f_1^{(l)}(z) \sum_{j=0}^{p-m} (-1)^j \binom{p-m}{j} \frac{(p-j)!}{(l-j)!} \\ 
    &= \frac{(q-m+l)!(p-l)!}{m!} f_1^{(l)}(z) \sum_{j=0}^{p-m} (-1)^j \binom{p-m}{j} \binom{p-j}{l-j}.
    \end{align*} 
    Now we simplify the sum:
    \begin{align*}
    \sum_{j=0}^{p-m} (-1)^j \binom{p-m}{j} \binom{p-j}{l-j} &= \sum_{j=0}^{p-m} (-1)^j \binom{p-m}{j} \operatorname{coeff}_{x^l}  x^j (1+x)^{p-j} \\ 
    &= \operatorname{coeff}_{x^l} (1+x)^p \sum_{j=0}^{p-m} \binom{p-m}{j} \left( \frac{-x}{1+x} \right)^j \\ 
    &= \operatorname{coeff}_{x^l} (1+x)^p \left( 1 - \frac{x}{1+x} \right)^{p-m} \\ 
    &= \operatorname{coeff}_{x^l} (1+x)^m \\ 
    &= \binom{m}{l}. 
    \end{align*} Therefore 
    \begin{align*} P_z^{(q-m+l)}(z) = \frac{(q-m+l)!(p-l)!}{l! (m-l)!} f_1^{(l)}(z) = (p-m)!(q-m)! \binom{p-l}{m-l} \binom{q-m+l}{l} f_1^{(l)}(z).
    \end{align*} 
    This proves formula \eqref{eq: P_u^{(n-k+l)} and f^{(l)} at u}.
\end{proof}

\begin{lemma}
\label{2026-07-09-lemma}
Let $f_1\in \overline{\mathcal P}_p$, $f_2\in \overline{\mathcal P}_q$ and let
$0\le m\le \min\{p,q\}$. Then for every $0 \le k \le q - m$, we have 
\begin{align*}
\langle f_1^{(p-m)}, f_2\rangle_q
 =    \langle f_1^{(p-m)}, f_2^{(k)}\rangle_{q-k}.
\end{align*}
\end{lemma}

\begin{proof}
Since \(f_1\in \overline{\mathcal P}_p\), we have $f_1^{(p-m+j)}(0)=0$, for every $j>m$.
By definition of the bilinear pairing,
\begin{align*}
    \langle f_1^{(p-m)},f_2\rangle_q
    &= \sum_{j=0}^{q} (-1)^j f_1^{(p-m+j)}(0)f_2^{(q-j)}(0)
= \sum_{j=0}^{m} (-1)^j f_1^{(p-m+j)}(0) f_2^{(q-j)}(0) \\
&= \sum_{j=0}^{q-k} (-1)^j f_1^{(p-m+j)}(0) f_2^{(q-j)}(0),
\end{align*}
since $m\le q-k$ all additional terms with \(m<j\le q-k\) vanish.

On the other hand,
\[
    \langle f_1^{(p-m)} ,f_2^{(k)}\rangle_{q-k}
    =
    \sum_{j=0}^{q-k}
    (-1)^j f_1^{(p-m+j)}(0)
    \big(f_2^{(k)}\big)^{(q-k-j)}(0)
    =
    \sum_{j=0}^{q-k}
    (-1)^j f_1^{(p-m+j)}(0)f_2^{(q-j)}(0),
\]
completing the proof.
\end{proof}

\begin{lemma}
    \label{2026-07-16-lem}
    Let $f_1 \in \overline{\mathcal{P}}_p$ and $1 \leq l \leq p$. Then for every $\gamma \in \C$, we have for all $z \in \C$, 
    \begin{equation*}
        \frac{\partial}{\partial \gamma} \DD_\gamma^{l} f_1(z) = l \DD_\gamma^{l-1} f_1'(z).
    \end{equation*}
\end{lemma}

\begin{proof}
    By Corollary~\ref{2026-07-08-cor}, applied with 
$m = l$, $\alpha_1 = \cdots = \alpha_m = \gamma$, $q$ replaced by $p$, $f_2$ replaced by $f_1$, and $f_1(u) = (\gamma - u)^l$, we have
\begin{align*}
    \DD_\gamma^{l} f_1(z) &= \frac{(-1)^{p-l}}{(p-l)!}  \langle (u-z)^{p-l} (\gamma-u)^l, f_1(u)  \rangle_p.
\end{align*}    
On the one hand, differentiating both sides with respect to $\gamma$, gives
\begin{align*}
 \frac{\partial}{\partial \gamma } \DD_\gamma ^{l} f_1(z) &=  l  \frac{(-1)^{p-l}}{(p-l)!} \left \langle (u-z)^{p-l} (\gamma -u)^{l-1}, f_1(u) \right \rangle_p.
\end{align*}
On the other hand, applying Corollary~\ref{2026-07-08-cor} again,  with $m = l$, $\alpha_1 = \cdots = \alpha_{m-1} = \gamma$, $\alpha_m = \infty$, $q$ replaced by $p$, $f_2$ replaced by $f_1$, and $f_1(v) = (\gamma -v)^{l-1}$, we have
\begin{align*}
l \DD_\gamma ^{l-1} f_1'(z) &= l \frac{\partial}{\partial z} \DD_\gamma ^{l-1} f_1(z) 
= l  \DD_\infty \DD_\gamma ^{l-1} f_1(z) 
=  l  \frac{(-1)^{p-l}}{(p-l)!} \left \langle (u-z)^{p-l} (\gamma -u)^{l-1}, f_1(u) \right \rangle_p.
\end{align*}
Comparing the right-hand sides of the last displayed equations concludes the proof.
\end{proof}

\begin{lemma}
\label{lem: downward one-step identities}
Let $f_1\in \overline{\mathcal P}_p$, $f_2\in \overline{\mathcal P}_q$ and $\alpha, \beta \in \C$ and recall that $\DD_\alpha f_1 \in \overline{\mathcal P}_{p-1}$ and $\DD_\beta f_2 \in \overline{\mathcal P}_{q-1}$. 

If $0\leq m  \leq \min\{p-1,q\}$, then for all $z \in \C$
\begin{equation}
\label{eq:  downward one-step identity 1}
g_m(\DD_\alpha f_1,f_2)(z)
= \frac{1}{p+q-2m} (
(p-m)
\DD_\alpha g_m(f_1,f_2)(z)
+
(m+1)
(z-\alpha)g_{m+1}(f_1,f_2)(z)).
\end{equation}

If $0\leq m \leq \min\{p,q-1\}$, then for all $z \in \C$
\begin{equation}
\label{eq:  downward one-step identity 2}
g_m(f_1,\DD_\beta f_2)(z)
= \frac{1}{p+q-2m}(
(q-m)
\DD_\beta g_m(f_1,f_2)(z)
-
(m+1)
(z-\beta)g_{m+1}(f_1,f_2)(z)).
\end{equation}
Formulas, when $\alpha$ or $\beta$ is $\infty$ can be obtained by linearity of the covariant and continuity.
\end{lemma}

\begin{proof}

The proof is divided into two cases.

{\bf Case 1.} Assume $m+1 \le \min \{ p , q\}$, that is $g_{m+1}(f_1,f_2)(z)$ is well-defined.
Since 
\begin{align}
\label{2026-07-23-ident}
\DD_\alpha f_1(u)=\DD_z f_1(u)+(\alpha-z)f_1'(u),
\end{align}
the linearity of polar derivatives gives
\begin{align}
\label{2026-07-21-ident}
\DD_z^{p-m-1}\DD_\alpha f_1(u)
=
\DD_z^{p-m} f_1(u)
+
(\alpha-z)\DD_z^{p-m-1} f_1'(u).
\end{align}
Apply Theorem~\ref{thm: identity on g_m, D_u and apolarity} to
$\DD_\alpha f_1$ and $f_2$, to obtain
\begin{align}
g_m(\DD_\alpha f_1,f_2)(z)
&=
\frac{(-1)^{q-m}}{(p-m-1)!(q-m)!}
\left\langle
(u-z)^{q-m}\DD_z^{p-m-1}\DD_\alpha f_1(u),
f_2(u)
\right\rangle_q
\nonumber\\
&=
(p-m)g_m(f_1,f_2)(z)+
\frac{(-1)^{q-m}(\alpha -z)}
{(p-m-1)!(q-m)!}
\left\langle
(u-z)^{q-m}\DD_z^{p-m-1}f_1'(u),
f_2(u)
\right\rangle_q \label{eq: g_m(D_u f_1, f_2) 1},
\end{align}
where in the second equality, we used \eqref{2026-07-21-ident}.
To find a different expression for the second term, we proceed by differentiating the identity from Theorem~\ref{thm: identity on g_m, D_u and apolarity}: 
\begin{equation*}
    g_m(f_1, f_2)(z) = \frac{(-1)^{q-m}}{(p-m)!(q-m)!} \langle (u-z)^{q-m} \DD_z^{p-m} f_1(u), f_2(u) \rangle_{q}
\end{equation*}
with respect to $z$. Using Lemma~\ref{2026-07-16-lem}, with $l$ replaced by $p-m$, $\gamma$ by $z$ and $z$ by $u$, we have
\begin{equation*}
    \frac{\partial}{\partial z} \DD_z^{p-m} f_1(u) = (p-m) \DD_z^{p-m-1} f_1'(u).
\end{equation*}
Hence using Leibniz rule for polar derivatives, we get
\begin{align}
\frac{d}{dz}g_m(f_1,f_2)(z)
&= 
\frac{(-1)^{q-m}}{(p-m)!(q-m)!}  \langle \frac{\partial}{\partial z} (u-z)^{q-m} \DD_z^{p-m} f_1(u), f_2(u)  \rangle_{q} \nonumber \\
&=
\frac{(-1)^{q-m}}{(p-m)!(q-m)!} \big(
-(q-m)
\langle
(u-z)^{q-m-1}\DD_z^{p-m}f_1(u),
f_2(u)
\rangle_q \label{eq:left-step-derivative} \\
&\hspace{0.5cm}+
(p-m)
\langle
(u-z)^{q-m}\DD_z^{p-m-1}f_1'(u),
f_2(u)
\rangle_q \big).
\nonumber
\end{align}
For the calculation below, note that $\DD_z^{p-m-1}f_1 \in \overline{\mathcal P}_{m+1}$, then, using the definition of polar derivative, we have
\begin{align*}
\DD_z^{p-m}f_1(u) &= \DD_z(\DD_z^{p-m-1} f_1(u)) \\
&=
(m+1)\DD_z^{p-m-1}f_1(u)
- (u-z)\left(\frac{\partial}{\partial u} \DD_z^{p-m-1}f_1(u)\right) \\
&= (m+1) \DD_z^{p-m-1}f_1(u)
- (u-z) \DD_z^{p-m-1}f_1'(u)
\end{align*}
where the last equality follows from the commutativity of polar derivatives.

Substituting this into \eqref{eq:left-step-derivative} yields
\begin{align*}
    \frac{d}{dz}g_m(f_1,f_2)(z)
&= 
\frac{(-1)^{q-m}}{(p-m)!(q-m)!} \Big(  - (q-m)(m+1) \langle (u-z)^{q-m-1} \DD_z^{p-m-1} f_1(u), f_2(u) \rangle_q \\
&\hspace{0.5cm}+ (q-m) \langle (u-z)^{q-m} \DD_z^{p-m-1} f_1'(u), f_2(u) \rangle_q \\
&\hspace{0.5cm}+ (p-m) \langle (u-z)^{q-m} \DD_z^{p-m-1} f_1'(u), f_2(u) \rangle_q \Big).
\end{align*}
Apply Theorem~\ref{thm: identity on g_m, D_u and apolarity} to the first term above and then add the remaining two terms to obtain
\begin{align*}
  \frac{d}{dz}g_m(f_1,f_2)(z)&= \frac{(-1)^{q-m}}{(p-m)!(q-m)!} 
\Big( (-1)^{q-m}  (q-m)!(m+1) (p-m-1)! g_{m+1}(f_1, f_2)(z) \\
&\hspace{0.5cm}+ (p+q-2m) \langle (u-z)^{q-m} \DD_z^{p-m-1} f_1'(u), f_2(u) \rangle_q \Big) \\
&= \frac{m+1}{p-m} g_{m+1}(f_1, f_2)(z) + \frac{(-1)^{q-m} (p+q-2m)}{(p-m)!(q-m)!} \langle (u-z)^{q-m} \DD_z^{p-m-1} f_1'(u), f_2(u) \rangle_q.
\end{align*}
This allows us to express the second term in \eqref{eq: g_m(D_u f_1, f_2) 1} as follows
\begin{align}
\frac{(-1)^{q-m} (\alpha -z)}
{(p-m-1)!(q-m)!}
&\left\langle
(u-z)^{q-m}\DD_z^{p-m-1}f_1'(u),
f_2(u)
\right\rangle_q \nonumber \\
&= (\alpha -z) \left(
\frac{p-m}{p+q-2m}
\frac{d}{dz}g_m(f_1,f_2)(z)  
-
\frac{m+1}{p+q-2m}
g_{m+1}(f_1,f_2)(z) \right).
\label{eq:left-step-intermediate}
\end{align}
Substituting \eqref{eq:left-step-intermediate} into
\eqref{eq: g_m(D_u f_1, f_2) 1}, we obtain
\begin{align*}
g_m(\DD_\alpha f_1,f_2)(z)
&=
(p-m)g_m(f_1,f_2)(z)
+
(\alpha -z)
\bigg(
\frac{p-m}{p+q-2m}
\frac{d}{dz}g_m(f_1,f_2)(z) \\
&\hspace{0.5cm} -
\frac{m+1}{p+q-2m}
g_{m+1}(f_1,f_2)(z)
\bigg)
\\
&=
\frac{1}{p+q-2m} (
(p-m)
\DD_\alpha  g_m(f_1,f_2)(z)
+
(m+1)
(z-\alpha )g_{m+1}(f_1,f_2)(z)).
\end{align*}
This establishes the first case.

{\bf Case 2.} Assume $m+1 > \min \{ p , q\}$. Then $\min \{ p , q\} - 1 < \min \{ p-1 , q\}$ implies that $\min \{ p , q\} = q$ and $q < p$, hence $m+1 > q$, and since $m  \leq \min\{p-1,q\} = q$, we obtain $m=q < p$.  Then \eqref{eq:left-step-derivative} becomes
\begin{align*}
    \frac{d}{dz} g_m(f_1, f_2)(z) = \frac{1}{(p-m-1)!} \langle \DD_z^{p-m-1} f_1'(u), f_2(u) \rangle_q.
\end{align*}
Hence using the definition of polar derivative, followed by Theorem~\ref{thm: identity on g_m, D_u and apolarity}, and then formula \eqref{2026-07-23-ident}, we obtain
\begin{align*}
    \DD_\alpha  g_m(f_1, f_2)(z) &= (p-m) g_m(f_1, f_2)(z) + (\alpha - z) \frac{d}{dz} g_m(f_1, f_2)(z) \\
    &= \frac{1}{(p-m-1)!} \langle \DD_z^{p-m} f_1(u) + (\alpha - z) \DD_z^{p-m-1} f_1'(u), f_2(u) \rangle_q \\
    &= \frac{1}{(p-m-1)!} \left\langle \Big(\DD_z + (\alpha-z) \frac{d}{du}\Big) \DD_z^{p-m-1} f_1(u), f_2(u) \right \rangle_q \\
    &= \frac{1}{(p-m-1)!} \left\langle \DD_\alpha  \DD_z^{p-m-1} f_1(u), f_2(u) \right \rangle_q \\
    &=  \frac{1}{(p-m-1)!} \left\langle \DD_z^{p-m-1} (\DD_\alpha  f_1(u)), f_2(u) \right \rangle_q \\
    &= g_m(\DD_\alpha  f_1, f_2)(z).
\end{align*}
This fully establishes the first formula. 

Using \eqref{2026-07-08-switch} to switch $f_1$ and $\DD_\beta f_2$ in $g_m$ and apply the first formula, we get the second formula.
\end{proof}

\begin{lemma}
    \label{lem: one-step multiplication identity}
    Let $f_1\in\overline{\mathcal P}_p$,
    $f_2\in\overline{\mathcal P}_q$,  $h(z) \in\overline{\mathcal P}_1$, and let $1\leq m\leq\min\{p,q\}$. \\    
    If $h(z) = z- \beta$, for $\beta \in \C$, then we have
    \begin{equation}
        \label{eq: one-step multiplication equivalence}
            g_m(f_1,hf_2) 
            =\frac{p+q-m+2}{p+q-2m+2}hg_m(f_1,f_2) 
            + \frac{p-m+1}{p+q-2m+2}\DD_\beta g_{m-1}(f_1,f_2).
    \end{equation}
      If $h(z) = \beta$, for $\beta \in \C$, then we have
    \begin{equation}
        \label{eq: one-step multiplication equivalence-1}
            g_m(f_1,hf_2) 
            =\frac{p+q-m+2}{p+q-2m+2}\beta g_m(f_1,f_2) 
            - \frac{p-m+1}{p+q-2m+2} \beta \DD_\infty g_{m-1}(f_1,f_2).
    \end{equation}
    In both cases, $hf_2 \in \overline{\mathcal P}_{q+1}$.
\end{lemma}

\begin{proof}
Suppose first that $h(z) = z- \beta$.
    For $1\leq m\leq\min\{p,q\}$, using Theorem~\ref{thm: identity on g_m, D_u and apolarity}, we have
\begin{align*}
    g_m(f_1,hf_2)(z) &= \frac{(-1)^{q-m+1}}{(p-m)!(q-m+1)!}
    \left\langle
        (u-z)^{q-m+1}\DD_z^{p-m}f_1(u),
        (u-\beta)f_2(u)
    \right\rangle_{q+1} \\
    &= \frac{(-1)^{-m}}{(p-m)!(q-m+1)!}
    \left\langle
       (u-\beta)f_2(u)
    ,  (u-z)^{q-m+1}\DD_z^{p-m}f_1(u)
   \right\rangle_{q+1} \\
    &=\frac{(-1)^{-m+1}}{(p-m)!(q-m+1)!}
    \left\langle
        f_2(u),  \DD_\beta\Big((u-z)^{q-m+1}\DD_z^{p-m}f_1(u)\Big)
    \right\rangle_q \\
    &=\frac{(-1)^{q-m+1}}{(p-m)!(q-m+1)!}
    \Big(
        \left\langle
            \big(\DD_\beta(u-z)^{q-m+1}\big)
            \DD_z^{p-m}f_1(u),f_2(u)
        \right\rangle_q \\
    &\hspace{0.5cm} +\left\langle
            (u-z)^{q-m+1}\DD_z^{p-m}\DD_\beta f_1(u),
            f_2(u)
        \right\rangle_q
    \Big) \\
    &=\frac{(-1)^{q-m}(z-\beta)}{(p-m)!(q-m)!}
    \left\langle
        (u-z)^{q-m}\DD_z^{p-m}f_1(u),f_2(u)
    \right\rangle_q \\
    &\hspace{0.5cm} +\frac{(-1)^{q-m+1}}{(p-m)!(q-m+1)!}
    \left\langle
        (u-z)^{q-m+1}\DD_z^{p-m}\DD_\beta f_1(u),
        f_2(u)
    \right\rangle_q \\
    &=(z-\beta)g_m(f_1,f_2)(z)
   +g_{m-1}(\DD_\beta f_1,f_2)(z).
\end{align*}
The third equality uses Corollary~\ref{2026-07-08-cor}.
The fourth equality uses the product rule and commutativity of polar
derivatives, and the fifth equality uses $\DD_\beta(u-z)^{q-m+1}=(q-m+1)(\beta-z)(u-z)^{q-m}$, where we treated $z$ as fixed and $u$ as the variable. Finally, the last equalities follow from
Theorem~\ref{thm: identity on g_m, D_u and apolarity} again.

Finally, using \eqref{eq:  downward one-step identity 1}, with the index $m$ replaced by $m-1$, and $\alpha$ by $\beta$, we get
\begin{equation*}
    g_{m-1}(\DD_\beta f_1, f_2)(z)
        = \frac{1}{p+q-2m+2}(
        (p-m+1)
        \DD_\beta g_{m-1}(f_1,f_2)(z)
        +
        m
        (z-\beta)g_{m}(f_1,f_2)(z)).
\end{equation*}
Substituting this into the preceding identity proves \eqref{eq: one-step multiplication equivalence}.

To show the second case, we continue from \eqref{eq: one-step multiplication equivalence} by expanding the polar derivative $\DD_\beta$:
\begin{align*}
g_m(f_1,(z - \beta)f_2) 
            &=\frac{p+q-m+2}{p+q-2m+2} (z - \beta) g_m(f_1,f_2)  \\
            & \hspace{0.5cm} + \frac{p-m+1}{p+q-2m+2}\big( (p+q-2m+2) g_{m-1}(f_1,f_2) + (\beta - z) \DD_\infty g_{m-1}(f_1,f_2) \big).
\end{align*}
Comparing the coefficients of \(\beta\), using bilinearity with the formal degrees fixed, yields 
\eqref{eq: one-step multiplication equivalence-1}.
\end{proof}

{\bf Acknowledgements}. The first author is grateful for the hospitality of the Faculty of Mathematics at the University of Sofia, Bulgaria, during the Summer of 2026 and especially to Professor Geno Nikolov for introducing him to the paper by Obreshkov, \cite{[Obr63]}.


\begin{thebibliography}{9}

\bibitem{[AC12]}
Abdelmalek Abdesselam and Jaydeep Chipalkatti.
Quadratic involutions on binary forms,
{\it Michigan Math. J. },   61:279--296, 2012.

\bibitem{[AC19]}
Abdelmalek Abdesselam and Jaydeep Chipalkatti.
Quadratic involutions on binary forms,
arXiv:1008.3117, v3, 2019.

\bibitem{[Bea95]}
Alan F. Beardon.
\emph{The Geometry of Discrete Groups}, volume 91.
Springer-Verlag, New York, 1995.

\bibitem{[BS25]}
Shubhankar Bhatt and Hristo S. Sendov.
On polar convexity in finite-dimensional euclidean spaces.
\emph{Canadian Journal of Mathematics}, 77(6):2111--2147, 2025.

\bibitem{[Die32]}
Jean Dieudonn\'e.
Sur le th\'eor\`eme de Grace et les relations alg\'ebriques analogues.
\emph{Bulletin de la Soci\'et\'e Math\'ematique de France},
60:173--196, 1932.

\bibitem{[Goo62]}
Ruth Goodman.
K-polar polynomials.
\emph{Pacific Journal of Mathematics}, 12(4):1277--1288, 1962.

\bibitem{[Obr63]}
Nikola Obreshkov.
On some algebraic covariants and the zeros of polynomials.
\emph{Izv. Inst. Mat. Acad. Bulgare Sci.},
7(1963):89--126, 1963.

\bibitem{[Olv99]}
Peter J. Olver.
\emph{Classical Invariant Theory}.
London Mathematical Society Student Texts.
Cambridge University Press, 1999.

\bibitem{[SS19]}
Blagovest Sendov and Hristo Sendov.
Duality between loci of complex polynomials and the zeros of polar derivatives.
\emph{Mathematical Proceedings of the Cambridge Philosophical Society},
167(1):65--87, 2019.



\end{thebibliography}

\end{document}